\documentclass{article}
\usepackage[T1]{fontenc}
\usepackage{arxiv}
\usepackage{microtype}
\usepackage{graphicx}
\usepackage{booktabs}
\usepackage[round,authoryear]{natbib}
\usepackage{xcolor}
\usepackage[colorlinks=true,linkcolor=blue,citecolor=blue,urlcolor=blue]{hyperref}
\usepackage{amsmath,amssymb,amsthm}
\usepackage{tikz}
\usetikzlibrary{arrows.meta}
\definecolor{curveblue}{RGB}{25,80,126}
\definecolor{curvered}{RGB}{161,62,30}
\definecolor{curveteal}{RGB}{0,103,94}
\theoremstyle{plain}
\newtheorem{theorem}{Theorem}[section]
\newtheorem{lemma}[theorem]{Lemma}
\newtheorem{corollary}[theorem]{Corollary}
\theoremstyle{definition}
\newtheorem{assumption}[theorem]{Assumption}
\newcommand{\R}{\mathbb R}
\newcommand{\E}{\mathbb E}
\newcommand{\Prob}{\mathbb P}
\newcommand{\ind}{\mathbf 1}
\newcommand{\cO}{\mathcal O}
\newcommand{\ip}[2]{\langle #1,#2\rangle}
\newcommand{\grad}{\nabla f}
\newcommand{\ee}{\mathrm e}
\allowdisplaybreaks[2]

\title{When Does AdaGrad-Norm Converge under Heavy-Tailed Noise?}
\renewcommand{\shorttitle}{Convergence of AdaGrad-Norm under Heavy-Tailed Noise}
\author{Wei Jiang\\
  School of Computer Science and Engineering\\
  Nanjing University of Science and Technology}
\date{}
\hypersetup{pdftitle={When Does AdaGrad-Norm Converge under Heavy-Tailed Noise?},
  pdfauthor={Wei Jiang},pdfkeywords={Stochastic optimization, AdaGrad-Norm, heavy-tailed noise}}
\begin{document}
\maketitle

\begin{abstract}
In this paper, we investigate the convergence of AdaGrad-Norm for stochastic non-convex optimization with i.i.d.\ additive noise $\xi$ of mean zero.
Let $X=\|\xi\|$ and suppose that $X$ and $\|\E[\xi\mid X]\|$ have finite moments of orders $p$ and $s$, respectively, where $1<p\le s\le2$.
For smooth functions bounded from below, we prove that the average squared gradient norm converges to zero in expectation and almost surely for every fixed problem if and only if $1/p+2/s\le5/2$.
With only a finite $p$-th moment, the condition reduces to $p\ge6/5$, and convergence can be arbitrarily slow at equality.
When the condition fails, we construct a fixed one-dimensional example on which the average converges to zero along one subsequence and to a positive constant along another, almost surely.
We also give the corresponding condition for coordinatewise AdaGrad and establish a tight worst case rate of $\Theta(T^{1/r-1}\log T)$ in expectation for AdaGrad-Norm when $\Prob(X>x)=\Theta(x^{-r})$ with $1<r<2$.
\end{abstract}

\section{Introduction}
\label{sec:intro}

We consider the stochastic optimization problem
\begin{equation}
  \min_{x\in\R^d} f(x),
  \label{eq:prob}
\end{equation}
where $f:\R^d\to\R$ is smooth and possibly non-convex.
At each iteration, we have access to a stochastic gradient $g_t=\grad(x_t)+\xi_t$, where $\xi_t$ is an independent copy of a random vector $\xi$ with $\E[\xi]=0$.

AdaGrad \citep{duchi2011adaptive} adjusts the learning rate according to the stochastic gradients received so far.
A widely studied variant is AdaGrad-Norm \citep{ward2019adagrad}, which uses the same learning rate for all coordinates.
Given an initial point $x_1$ and two constants $\eta,A_0>0$, it updates
\begin{equation}
  A_t^2=A_{t-1}^2+\|g_t\|^2,\qquad
  x_{t+1}=x_t-\frac{\eta}{A_t}g_t .
  \label{eq:agn}
\end{equation}
Note that the current stochastic gradient $g_t$ is also used to determine $A_t$.
Thus, no matter how large $\|g_t\|$ is, we always have $\|x_{t+1}-x_t\|\le\eta$.
However, a single large stochastic gradient may significantly reduce the learning rates in all subsequent iterations.

When the noise has bounded variance, the convergence of AdaGrad-Norm has been extensively studied \citep{ward2019adagrad,faw2022power,wang2023convergence,jin2024stability}.
When the noise only has a finite $p$-th moment for some $1<p\le2$, \citet[Theorem~C.1]{liu2026can} obtained a rate of $\widetilde{\cO}(T^{1/p-3/4})$ for the average gradient norm.
This bound vanishes only when $p>4/3$.
By further assuming that $f$ is bounded both above and below, \citet[Theorem~4.2]{liu2026can} obtained a rate of $\cO(T^{1/(2p)-1/2})$ for all $1<p\le2$.

In this paper, we only require a lower bound on $f$ and focus on additive noise.
We measure the performance of AdaGrad-Norm by the average squared gradient norm
\begin{equation}
  G_T=\frac{1}{T}\sum_{t=1}^T\|\grad(x_t)\|^2 .
  \label{eq:GT}
\end{equation}
Recently, \citet{jin2027heavy} showed that for Adam with $\beta_2=1-1/T$, the worst case of $\E[G_T]$ is bounded away from zero at $p=6/5$.
Their lower bound allows a different problem for each $T$.
Such a bound does not tell us whether $G_T$ converges to zero as we keep running an algorithm on one problem.
Here we fix $f$, $x_1$, the distribution of $\xi$ and the parameters in \eqref{eq:agn}.
We are interested in the following question: 
\emph{Under what moment conditions does AdaGrad-Norm ensure that $G_T$ converges to zero?}

To see how the direction of the noise affects the update, consider a stationary point in one dimension.
Suppose that $\xi$ takes values $-1$ and $2$ with probabilities $2/3$ and $1/3$, respectively.
For $A_{t-1}=a$, the expected displacement is
\[
 \frac{2\eta}{3}
 \left(\frac{1}{\sqrt{a^2+1}}-\frac{1}{\sqrt{a^2+4}}\right)>0 .
\]
Now multiply $\xi$ by an independent random sign which takes values $1$ and $-1$ with equal probabilities.
The distribution of $A_t$ at this point remains the same, while the expected displacement becomes zero.
This example motivates us to consider the magnitude of the noise and its conditional mean separately. Let
\begin{equation}
    X=\|\xi\|,\qquad M(X)=\E[\xi\mid X].
    \label{eq:MX}
\end{equation}
For the first distribution, $M(1)=-1$ and $M(2)=2$.
For the second one, $M(1)=M(2)=0$.

Our contributions are summarized as follows.
\begin{itemize}
\item
Suppose $\E[X^p]<\infty$ and $\E[\|M(X)\|^s]<\infty$ for $1<p\le s\le2$.
We show that AdaGrad-Norm converges in expectation and almost surely in terms of \eqref{eq:GT} for every problem in this class if and only if
\begin{equation}
             \frac1p+\frac2s\le\frac52 .
             \label{eq:threshold}
\end{equation}
By setting $s=p$, we obtain the exact threshold $p=6/5$ under a single moment assumption.
We further determine the best possible powers of $T$ for different values of $p$ and $s$.
\item
When equality holds in \eqref{eq:threshold}, $G_T$ converges to zero on every fixed problem, but the convergence can be arbitrarily slow.
When \eqref{eq:threshold} is violated, we construct a smooth function on $\R$ and one noise distribution such that $\liminf_T G_T=0<\limsup_T G_T$ almost surely.
This is true even if $x_1$ is a global minimizer and the gradient is bounded.
\item
We further study noise distributions whose tail probabilities are of order $x^{-r}$.
For each such distribution, we obtain a tight rate of $\Theta(T^{1/r-1}\log T)$ for the worst case of $\E[G_T]$ over smooth functions with a bounded initial gap.
The logarithmic factor is necessary even for a single fixed function along a subsequence.
In particular, convergence is guaranteed even for $1<r<6/5$.
\item
We also establish the corresponding condition for coordinatewise AdaGrad in a fixed dimension.
The two methods have the same threshold when $s=p$, but can behave differently on the same problem when $s>p$.
\end{itemize}

\section{Convergence of AdaGrad-Norm}
\label{sec:results}

\subsection{Assumptions}

Throughout this paper, $\|\cdot\|$ denotes the Euclidean norm.

\begin{assumption}[Smoothness]\label{ass:smooth}
The objective function $f$ is $L$-smooth for some $L>0$, i.e., for any $x,y\in\R^d$,
\[
   \|\grad(x)-\grad(y)\|\le L\|x-y\|.
\]
\end{assumption}

\begin{assumption}[Bounded initial gap]\label{ass:gap}
The objective function is bounded from below, and $f(x_1)-f_*\le\Delta_f<\infty$, where $f_*=\inf_{x\in\R^d}f(x)$.
\end{assumption}

\begin{assumption}[Additive noise]\label{ass:iid}
After $x_t$ is determined, we draw a fresh sample $\xi_t$ from a fixed distribution with mean zero and set $g_t=\grad(x_t)+\xi_t$.
The samples are independent across iterations.
\end{assumption}

\begin{assumption}[Bounded moments]\label{ass:moment}
For some $1<p\le s\le 2$, $X$ and $M(X)$ in \eqref{eq:MX} satisfy
\[
  \E[X^p]<\infty,\qquad \E[\|M(X)\|^s]<\infty .
\]
\end{assumption}

By Jensen's inequality, we have
\[
 \E[\|M(X)\|^p]\le \E\big[\E[\|\xi\|^p\mid X]\big]=\E[X^p].
\]
When $s=p$, the second condition in Assumption~\ref{ass:moment} holds automatically.
When $\xi$ and $-\xi$ have the same distribution, $M(X)=0$ and we can take $s=2$ even if $\E[X^2]=\infty$.
In higher dimensions, $M(X)=0$ does not require symmetry.
For example, we can sample uniformly from the three vertices of an equilateral triangle centered at the origin.

\subsection{When does the average converge?}

We first give the convergence result for AdaGrad-Norm.
Both $\eta$ and $A_0$ in \eqref{eq:agn} can be any fixed positive constants.
For a fixed problem, $f$, $x_1$ and the distribution of $\xi$ are the same for all $T$.

\begin{theorem}\label{thm:main}
Under Assumptions~\ref{ass:smooth}--\ref{ass:moment}, AdaGrad-Norm guarantees
\begin{equation}
  \lim_{T\to\infty}\E[G_T]=0,\qquad
  \lim_{T\to\infty}G_T=0\quad\text{almost surely}
  \label{eq:converges}
\end{equation}
for every fixed problem if and only if $1/p+2/s\le 5/2$.
More specifically, the following statements hold.
\begin{enumerate}
\item
If $1/p+2/s=5/2$, for any positive sequence $r_T\to0$, there exists a fixed problem such that
\begin{equation}
 \begin{aligned}
  &\limsup_{T\to\infty}\frac{\E[G_T]}{r_T}=\infty,\\
  &\limsup_{T\to\infty}\frac{G_T}{r_T}=\infty\quad\text{almost surely}.
 \end{aligned}
 \label{eq:slow}
\end{equation}
\item
If $1/p+2/s>5/2$, there exists a fixed problem such that
\begin{align}
 &\liminf_{T\to\infty}\E[G_T]=0<
  \limsup_{T\to\infty}\E[G_T],\label{eq:osc-exp}\\
 &\liminf_{T\to\infty}G_T=0<\limsup_{T\to\infty}G_T\quad\text{almost surely}.
 \label{eq:osc-path}
\end{align}
\end{enumerate}
In both examples, $d=1$, $f(x)\to\infty$ as $|x|\to\infty$, $|f'(x)|\le1$ and $f(x_1)=f_*$.
We can also ensure $L\le1$ and both moments in Assumption~\ref{ass:moment} are at most one.
\end{theorem}

The condition in Theorem~\ref{thm:main} is necessary for a guarantee over the whole class.
For a particular noise distribution, convergence may still hold when the given moment orders violate \eqref{eq:threshold}.
We give such an example in Section~\ref{sec:tail}.
In \eqref{eq:slow}, we first specify the sequence $\{r_T\}$ and then choose one problem for all $T$.
In \eqref{eq:osc-exp} and \eqref{eq:osc-path}, the same two deterministic subsequences attain the lower and upper limits in expectation and almost surely.

Taking $s=p$ in Theorem~\ref{thm:main} gives the following result.

\begin{corollary}\label{cor:p}
Under Assumptions~\ref{ass:smooth}--\ref{ass:iid} and $\E[\|\xi\|^p]<\infty$ with $1<p\le 2$, \eqref{eq:converges} holds for every fixed problem if and only if $p\ge 6/5$.
At $p=6/5$, the convergence can be arbitrarily slow in the sense of \eqref{eq:slow}.
\end{corollary}

\textbf{Examples.}
We first show that $p<s$ is possible even for asymmetric noise in one dimension.
Let $Y\ge2$ satisfy $\E[Y^p]<\infty$ and $\E[Y^s]=\infty$.
With probability $1/(1+\E[Y^{p/s}])$, draw $Y$ and set
\[
 \xi=\begin{cases}
   Y,&\text{with probability }(1+Y^{p/s-1})/2,\\
   -Y,&\text{otherwise}.
 \end{cases}
\]
With the remaining probability, set $\xi=-1$.
Then $\E[\xi]=0$, $M(1)=-1$ and $M(X)=X^{p/s}$ for $X\ge2$.
Thus $\E[|M(X)|^s]=\E[X^p]<\infty$ even though $\E[X^s]=\infty$.

In one dimension, if $\xi$ has a density $q$, then for $x>0$,
\[
  M(x)=x\frac{q(x)-q(-x)}{q(x)+q(-x)}
\]
whenever the denominator is positive.
It follows that
\begin{align*}
 \E[|M(X)|^s]
 &=\int_0^\infty x^s
 \frac{|q(x)-q(-x)|^s}{[q(x)+q(-x)]^{s-1}}\,dx\\
 &\le\int_0^\infty x^s|q(x)-q(-x)|\,dx ,
\end{align*}
where we take $0/0=0$.
Hence the second moment condition on the antisymmetric part in \citet[Assumption~2.1]{puchkin2024breaking} implies $\E[|M(X)|^2]<\infty$ in this case.
Our assumption also applies to discrete distributions.

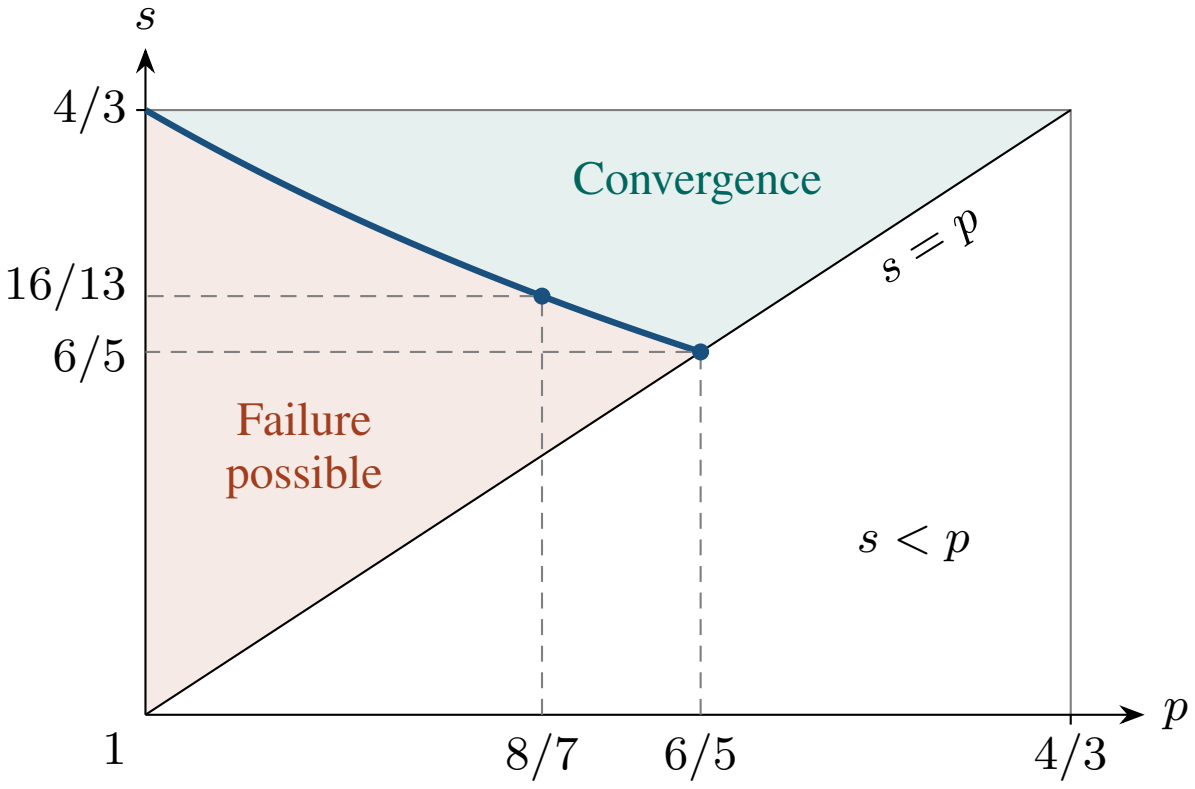
\begin{figure}[t]
\centering
\begin{tikzpicture}[x=1.02cm,y=1cm,>=Stealth,font=\small]
  \fill[curveteal!10] (0,4) -- (6,4) -- (3.6,2.4)
    -- plot[domain=3.6:0,samples=70] (\x,{12*(18-\x)/(54+5*\x)}) -- cycle;
  \fill[curvered!11] (0,0) -- (3.6,2.4)
    -- plot[domain=3.6:0,samples=70] (\x,{12*(18-\x)/(54+5*\x)}) -- cycle;
  \draw[thin,gray] (0,4)--(6,4)--(6,0);
  \draw[thin] (0,0)--(6,4);
  \draw[->] (0,0)--(6.48,0) node[right] {$p$};
  \draw[->] (0,0)--(0,4.41) node[above] {$s$};
  \draw[very thick,curveblue] plot[domain=0:3.6,samples=70] (\x,{12*(18-\x)/(54+5*\x)});
  \draw[densely dashed,gray] (2.57143,0)--(2.57143,2.76923)--(0,2.76923)
       (3.60,0)--(3.60,2.40)--(0,2.40);
  \draw[thin] (6,0)--(6,-.065) (0,4)--(-.06,4);
  \node[below left] at (0,0) {$1$};
  \node[below] at (2.57143,0) {$8/7$};
  \node[below] at (3.6,0) {$6/5$};
  \node[below] at (6,0) {$4/3$};
  \node[left] at (0,2.35) {$6/5$};
  \node[left] at (0,2.83) {$16/13$};
  \node[left] at (0,4) {$4/3$};
  \fill[curveblue] (2.57143,2.76923) circle(1.6pt) (3.60,2.4) circle(1.6pt);
  \node[curveteal] at (3.58,3.52) {Convergence};
  \node[curvered,align=center] at (1.03,1.75) {Failure\\possible};
  \node at (4.98,1.13) {$s<p$};
  \node[rotate=32,below] at (4.98,3.26) {$s=p$};
\end{tikzpicture}
\caption{Theorem~\ref{thm:main} for $1<p\le s\le4/3$. The blue curve is $1/p+2/s=5/2$. Convergence holds on and above the curve and for all $s\ge4/3$. The region $s<p$ is excluded.}
\label{fig:moments}
\end{figure}

\subsection{Convergence rates}

For ease of presentation, define
\begin{equation}
 H_s(T)=
 \begin{cases}
 T^{2/s-3/2}, &1<s<4/3,\\
 \log(\ee T), &4/3\le s\le 2 .
 \end{cases}
 \label{eq:H}
\end{equation}
The following theorem gives the dependence on $T$.
The constants in the upper bounds can depend on $L,\Delta_f,\eta,A_0,p,s$ and the distribution of $\xi$, but are independent of $T$.

\begin{theorem}\label{thm:upper}
Under Assumptions~\ref{ass:smooth}--\ref{ass:moment}, AdaGrad-Norm ensures that
\begin{equation}
 \E[G_T]=\cO\left(T^{1/p-1}H_s(T)\right).
 \label{eq:upper}
\end{equation}
Moreover, for $p<2$,
\begin{equation}
  \frac{G_T}{T^{1/p-1}H_s(T)}\longrightarrow 0
  \quad\text{almost surely and in expectation}.
  \label{eq:little}
\end{equation}
\end{theorem}

Figure~\ref{fig:moments} illustrates how the convergence guarantee changes with $p$ and $s$.
For example, let $p=8/7$.
When $s=p$, an oscillating example exists.
When $s=16/13$, the right hand side of \eqref{eq:upper} is $\cO(1)$.
It is \eqref{eq:little} that ensures convergence at this critical value.
By further increasing $s$ to $5/4$, we have $\E[G_T]=o(T^{-1/40})$.

To see whether the powers of $T$ in \eqref{eq:upper} can be improved, we define
\begin{equation}
  \gamma=\max\left\{\frac1p-1,\ \frac1p+\frac2s-\frac52\right\}.
  \label{eq:gamma}
\end{equation}
Here and below we take $\log 0=-\infty$.

\begin{theorem}\label{thm:power}
Under the conditions of Theorem~\ref{thm:upper}, we have
\begin{align}
 &\limsup_{T\to\infty}\frac{\log\E[G_T]}{\log T}\le\gamma ,
 \label{eq:power-exp}\\
 &\limsup_{T\to\infty}\frac{\log G_T}{\log T}\le\gamma
       \quad\text{almost surely} .
 \label{eq:power-path}
\end{align}
There is a fixed one-dimensional example with $L,\Delta_f\le1$ attaining equality in \eqref{eq:power-exp} and almost surely in \eqref{eq:power-path}.
If we further require $\|\grad(x)\|\le1$ for all $x$, the same result holds with $\gamma$ replaced by $\min\{\gamma,0\}$.
\end{theorem}

In particular, when $\gamma>0$, the average squared gradient norm can be unbounded along a subsequence.
For $s=p$ and $6/5<p<4/3$, we obtain the power $3/p-5/2$, which also appears in the analysis of Adam by \citet{jin2027heavy}.
Theorem~\ref{thm:power} concerns the power of $T$ on a fixed problem and does not assert matching logarithmic factors.

\textbf{Average gradient norm.}
For comparison with \citet[Theorem~C.1]{liu2026can}, by the Cauchy--Schwarz inequality,
\[
  \E\left[\frac1T\sum_{t=1}^T\|\grad(x_t)\|\right]
  \le\E[\sqrt{G_T}]\le\sqrt{\E[G_T]}.
\]
For $4/3\le p<2$, Theorem~\ref{thm:upper} gives an upper bound of $\cO(T^{1/(2p)-1/2}\sqrt{\log(\ee T)})$.
The constant can depend on the noise distribution.
In fact, the best possible power for the average gradient norm is $\gamma/2$ in the sense of Theorem~\ref{thm:power}, as shown in Appendices~\ref{app:consequences} and~\ref{app:convex}.
The threshold in Theorem~\ref{thm:main} is unchanged since on its examples $\|\grad(x)\|\le1$ and the average gradient norm is at least $G_T$.

\section{Analysis}
\label{sec:analysis}

In this section, we explain how the two moments enter the convergence rate and then present the main idea of our lower bound.
Detailed proofs are provided in the appendix.
We use $c$ and $C$ to denote positive constants independent of the iteration number. Their values may change from line to line.

\subsection{Bounding the effect of the current sample}
\label{sec:ideas}

For a given $a>0$, define
\[
 Q_a(z)=\frac{z}{\sqrt{a^2+\|z\|^2}},\qquad
 V(a)=\E\left[\min\left\{1,\frac{X^2}{a^2}\right\}\right].
\]
Then $x_{t+1}=x_t-\eta Q_{A_{t-1}}(g_t)$.
In the following, $\E_t$ takes expectation over the fresh sample at iteration $t$, with all earlier samples fixed.
For simplicity, write $\mu_t=\grad(x_t)$ and $m_t=\|\mu_t\|$.

We first consider the bias at $\mu_t=0$.
Since $\E[\xi]=0$, by \eqref{eq:MX} we have
\begin{align}
 u(a)&:=\|\E[aQ_a(\xi)]\|\notag\\
 &=\left\|\E\left[M(X)
       \left(\frac{a}{\sqrt{a^2+X^2}}-1\right)\right]\right\|\notag\\
 &\le \E\left[\|M(X)\|\min\left\{1,\frac{X^2}{a^2}\right\}\right]\notag\\
 &\le \big(\E[\|M(X)\|^s]\big)^{1/s} V(a)^{1-1/s},
 \label{eq:bias}
\end{align}
where the last step follows from H\"older's inequality and $v^{s/(s-1)}\le v$ for $0\le v\le1$.
For general $\mu_t$, we compare $Q_a(\mu_t+\xi_t)$ with $Q_a(\xi_t)$.
Note that $Q_a$ is the gradient of the convex function $\sqrt{a^2+\|z\|^2}$.
By lower bounding the Hessian along part of the line segment from $\xi_t$ to $\xi_t+\mu_t$, we obtain the following lemma.

\begin{lemma}\label{lem:drift}
Let $a=A_{t-1}$. For some constants $c,C>0$,
\begin{equation}
 \E_t\ip{\mu_t}{Q_a(g_t)}
 \ge c\frac{m_t^2}{a+m_t}-C\frac{u(a)^2}{a}.
 \label{eq:descent}
\end{equation}
\end{lemma}

The next step is to bound $V(A_{t-1})$ and $1/A_{t-1}$.
For nonzero noise, we show that their expectations are upper bounded by $C/t$ and $C/\sqrt{t}$, respectively.
These bounds still hold if we replace any one sample $\xi_i$ by a deterministic vector $z$ and recompute the subsequent iterates.
We use $\E_i^z$ to denote expectation in this case.
The vector $z$ can be arbitrarily large.

\begin{lemma}\label{lem:A}
Suppose $\Prob(X>0)>0$.
Under Assumption~\ref{ass:iid}, for any $q>0$,
\begin{align}
  \E_i^z[V(A_{t-1})^q]&\le C_q t^{-q},\notag\\
  \E_i^z[A_{t-1}^{-q}]&\le C_q t^{-q/2},
  \label{eq:inverse}
\end{align}
where $C_q$ is independent of $i,z$ and $t$.
\end{lemma}

A difficulty in proving Lemma~\ref{lem:A} is that the distribution of $g_t$ changes with $x_t$.
Let $\xi'$ be an independent copy of $\xi$.
For any vector $w$, we have
\[
 \|\xi-\xi'\|^2\le 2\|w+\xi\|^2+2\|w+\xi'\|^2.
\]
Taking $w=\grad(x_t)$, we can use the same distribution of $\xi-\xi'$ to study all the terms of $A_{t-1}^2$.
The details are given in Appendix~\ref{app:inverse}.

Combining \eqref{eq:bias} and \eqref{eq:inverse} and applying the Cauchy--Schwarz inequality, we have
\begin{align}
  \sum_{t=1}^T\E_i^z\left[\frac{u(A_{t-1})^2}{A_{t-1}}\right]
   &\le C\sum_{t=1}^T t^{2/s-5/2}\notag\\
   &\le C H_s(T).
   \label{eq:bias-sum}
\end{align}
If $\xi=0$ almost surely, the left hand side is zero.
This explains the dependence on $s$ in Theorem~\ref{thm:upper}.

\subsection{From a weighted sum to the average}
\label{sec:weights}

Let
\[
 W_T=\sum_{t=1}^T\frac{m_t^2}{A_{t-1}+m_t},\qquad
 U_T=\left(\sum_{t=1}^T\|\xi_t\|^2\right)^{1/2}.
\]
By smoothness, we have
\begin{align}
 f(x_{t+1})\le f(x_t)&-\eta\ip{\mu_t}{Q_{A_{t-1}}(g_t)}\notag\\
 &+\frac{L\eta^2}{2}\frac{\|g_t\|^2}{A_t^2}.
 \label{eq:smoothstep}
\end{align}
Note that
\[
 \sum_{t=1}^T \frac{\|g_t\|^2}{A_t^2}
 \le\sum_{t=1}^T \log\frac{A_t^2}{A_{t-1}^2}
 =\log\frac{A_T^2}{A_0^2}.
\]
Summing up \eqref{eq:smoothstep} and using Lemma~\ref{lem:drift} and \eqref{eq:bias-sum} give a bound on $\E[W_T]$.
To obtain a guarantee for $G_T$, we prove a stronger result.

\begin{lemma}\label{lem:weight}
Under Assumptions~\ref{ass:smooth}--\ref{ass:moment}, for all $i$ and $z$,
\begin{equation}
 \E_i^z[W_T^2]\le C H_s(T)^2.
 \label{eq:W}
\end{equation}
\end{lemma}

In the proof, we bound $\|g_i\|^2/A_i^2$ by one and take the logarithm only for the other iterations.
This is important since the logarithm of $A_T$ can be arbitrarily large when we fix $\xi_i=z$.

To see why we need \eqref{eq:W}, note that
\[
 A_T\le A_0+U_T+\sqrt{TG_T},\qquad m_t\le\sqrt{TG_T} .
\]
For every realization of the samples, it follows that
\begin{align}
 TG_T&\le(A_0+U_T+2\sqrt{TG_T})W_T\notag\\
 &\le C\left((1+U_T)W_T+W_T^2\right).
 \label{eq:transfer}
\end{align}
The main difficulty is to bound $\E[U_T W_T]$, since $\E[U_T^2]$ can be infinite.
Let $b=T^{1/p}$ and $X_i=\|\xi_i\|$.
For $X_i>b$, we first fix $\xi_i$ and apply Lemma~\ref{lem:weight} to obtain
\begin{align*}
 \E[X_i\ind_{\{X_i>b\}} W_T]
 &=\E\left[X_i\ind_{\{X_i>b\}}\E_i^{\xi_i}[W_T]\right]\\
 &\le C H_s(T)\E[X\ind_{\{X>b\}}].
\end{align*}
For $X_i\le b$, we apply the same argument to $X_i^2 W_T^2$.
As a result,
\begin{align}
 \frac{\E[U_T W_T]}{H_s(T)}
 &\le C\sqrt{T\E[X^2\ind_{\{X\le b\}}]}\notag\\
 &\quad + CT\E[X\ind_{\{X>b\}}]\notag\\
 &\le C T^{1/p}.
 \label{eq:UW}
\end{align}
Substituting \eqref{eq:UW} into \eqref{eq:transfer} yields \eqref{eq:upper}.
When $p<2$, both terms in \eqref{eq:UW} are $o(T^{1/p})$.
In Appendix~\ref{app:unweight}, we further sum the bounds on the truncated second moment and the remaining first moment over $T=2^k$ to establish almost sure convergence.
In particular, when $1/p+2/s=5/2$, we have $H_s(T)=T^{1-1/p}$ and \eqref{eq:little} gives \eqref{eq:converges}.

\subsection{Construction of a fixed example}
\label{sec:idea-lower}

We now explain why the two factors $H_s(T)$ and $T^{1/p}$ can appear on the same problem.
Consider $s<4/3$ and set $\eta=1$ for simplicity.
The idea of using an increasing part of the objective followed by a decreasing part is related to \citet{jin2027heavy}.
The difficulty here is that the noise distribution cannot change when the iterate reaches a different part of the function.
Moreover, the same construction has to work infinitely many times.

\begin{figure}[t]
\centering
\begin{tikzpicture}[x=0.88cm,y=0.90cm,>=Stealth,font=\small]
  \draw[->,thin] (-.15,0)--(8.25,0) node[below left] {$x$};
  \draw[->,thin] (0,-.08)--(0,3.00) node[left] {$f(x)$};
  \draw[gray,densely dashed] (.57,0)--(.57,.52)
    (3.80,0)--(3.80,2.12) (4.88,0)--(4.88,2.26) (7.06,0)--(7.06,1.12);
  \draw[very thick,curveblue] (.10,.73)--(.57,.52);
  \foreach \i in {0,1,2,3}{
    \begin{scope}[shift={({.57+.8075*\i},{.52+.40*\i})}]
      \draw[very thick,curveblue] (0,0)
        .. controls (.09,-.04) and (.23,.66) .. (.35,.6044)
        --(.8075,.40);
    \end{scope}
  }
  \draw[very thick,curvered] (3.80,2.12)
    .. controls (3.87,2.089) and (3.96,2.27) .. (4.03,2.36)
    .. controls (4.24,2.63) and (4.54,2.44) .. (4.88,2.26);
  \draw[very thick,curveteal] (4.88,2.26)--(7.06,1.12)
    .. controls (7.28,1.005) and (7.40,1.00) .. (7.60,.98);
  \draw[very thick,curveblue] (7.60,.98) .. controls (7.76,.96) and (7.88,1.54) .. (8.06,1.48);
  \draw[->,curveblue,line width=.75pt] (1.00,1.36)--(2.48,2.094);
  \draw[->,curveteal,line width=.75pt] (5.57,2.11)--(6.61,1.57);
  \draw[->,curvered,line width=.85pt] (3.76,2.23) to[bend left=65] (4.94,2.34);
  \node[above,curveblue] at (1.70,2.07) {$f'\le u_j$};
  \node[above,curveteal] at (6.40,2.08) {$f'=-b_j$};
  \node[curvered,above] at (4.35,2.93) {large sample};
  \draw[<->,thin] (.60,.28)--(3.77,.28) node[midway,fill=white,inner sep=1pt] {$D_j$};
  \draw[<->,thin] (4.91,.28)--(7.03,.28) node[midway,fill=white,inner sep=1pt] {$L_j$};
  \node[below] at (.57,0) {$\ell_j$};
  \node[below] at (3.80,0) {$B_j$};
  \node[below] at (4.88,0) {$a_j$};
\end{tikzpicture}
\caption{A simple sketch of part of the objective function used in the lower bound. The iterate crosses a series of small peaks and spends most of the remaining iterations on the long decreasing interval. The sketch is not drawn to scale.}
\label{fig:example}
\end{figure}
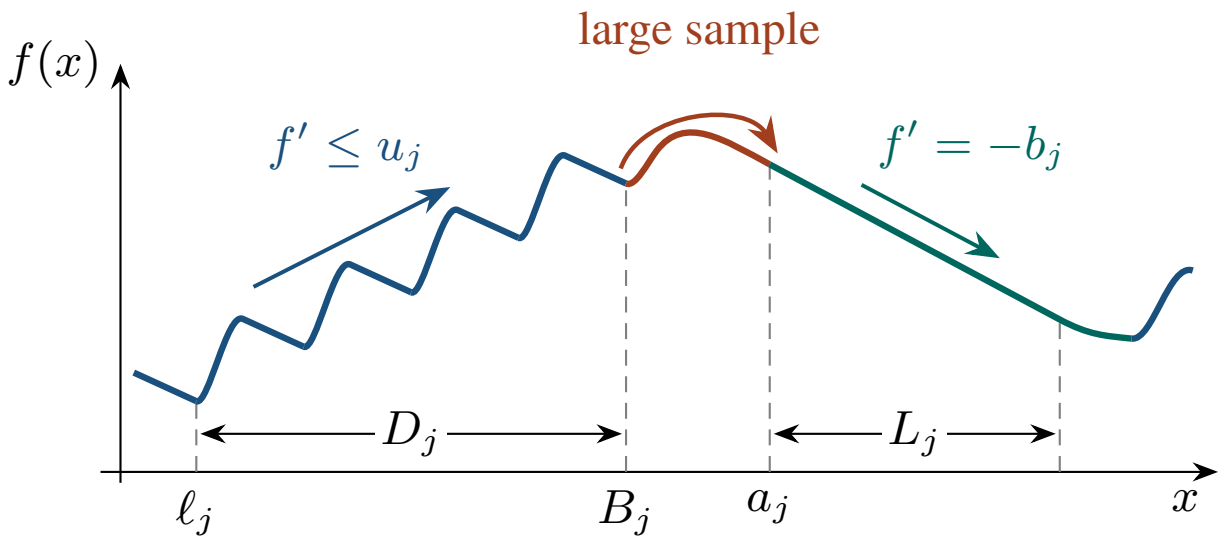

Consider one part of the function in Figure~\ref{fig:example}.
In addition to the frequent noise values $1/2$ and $-1/2$, we introduce two kinds of rare observations for each $j$.
Choose two increasing sequences of integers $T_j$ and $S_j$ with $T_j=o(S_j)$ and $S_j=T_j^{1+o(1)}$.
We will evaluate $G_T$ at $T=S_j$. To explain the main idea, we omit factors of the form $T_j^{o(1)}$ below.
\begin{itemize}
\item
One positive value of order $T_j^{1/s}$ is sampled with probability $1/(j^4S_j)$.
The probabilities of $1/2$ and $-1/2$ are chosen to make the overall mean zero.
Before observing any of the large values of index $j$ or higher, the remaining noise has mean $-2u_j$, where $u_j$ is of order $T_j^{1/s-1}$.
\item
Two opposite values of magnitude $H_j$ of order $T_j^{1/p}$ have the same probability $1/(2T_j)$.
They increase the denominator but make no contribution to $M(X)$, which allows $s$ to be larger than $p$.
\end{itemize}

On the first interval of length $D_j$ in Figure~\ref{fig:example}, the derivative is at most $u_j$ and its average over this interval is of order $u_j$.
Given that the sample is one of the remaining values, the mean of the stochastic gradient is at most $u_j-2u_j=-u_j$.
As the denominator grows roughly as $\sqrt t$, the iterate can move to the right by a distance of order $u_j\sqrt{T_j}$.
The resulting increase in the function value is of order
\begin{equation}
    u_j^2\sqrt{T_j}=T_j^{2/s-3/2+o(1)} .
    \label{eq:height}
\end{equation}
Near the end of this interval, we increase the derivative slightly to keep the iterate close to the local maximum until a large observation occurs.

Once an observation of magnitude $H_j$ occurs, the denominator becomes at least $H_j/2$.
The effect of a large denominator on an interval of constant derivative was also studied by \citet[Proposition~5]{yu2026problem} for Adam without weight decay.
On a subsequent interval with $f'(x)=-b_j$, the decrease in the function value due to the gradient over $S_j$ iterations is at most of order $b_j^2 S_j/H_j$.
Equating this quantity with \eqref{eq:height} gives
\begin{equation}
 b_j^2=T_j^{1/p+2/s-5/2+o(1)}.
 \label{eq:slope}
\end{equation}
Thus, we can keep $b_j$ constant when $1/p+2/s>5/2$.
At equality, $b_j$ can approach zero arbitrarily slowly relative to a prescribed rate.

There are two issues in making the above argument rigorous.
First, a large observation moves the iterate to the left with probability $1/2$.
We show that the displacements due to successive large observations are close to independent random signs divided by $1,\sqrt2,\sqrt3,\ldots$.
Since $\sum_{k=1}^\infty 1/k=\infty$, with high probability one of their partial sums is large enough to cross the local maximum.
Second, if the iterate fails to cross an early maximum, it may never reach the later ones.
For this reason, we divide the increasing part into short increases, each followed by a decrease with a small negative derivative.
We use only a subsequence of the indices $j$ for the function, but keep all the noise values.
Large observations of the intermediate indices give the iterate enough opportunities to cross the earlier maxima.
We also bound the movement in the opposite direction over all future iterations.
This allows us to prove \eqref{eq:osc-path} almost surely.
Appendices~\ref{app:return} and~\ref{app:example} give the details.
For $s\ge4/3$, a simpler convex example suffices for Theorem~\ref{thm:power}, as shown in Appendix~\ref{app:convex}.

\section{Noise with Power Law Tails}
\label{sec:tail}

The example in Section~\ref{sec:idea-lower} uses large noise values at widely separated scales.
The denominator can remain small until the first observation of magnitude $H_j$.
This motivates us to study what happens if the noise has a nonnegligible probability of being large at \emph{every} scale.
We replace Assumption~\ref{ass:moment} by the following one.

\begin{assumption}\label{ass:tail}
There exist $1<r<2$, $x_0>0$ and $0<c_1\le c_2$ such that for any $x\ge x_0$,
\begin{equation}
    c_1 x^{-r}\le\Prob(X>x)\le c_2 x^{-r}.
    \label{eq:tail}
\end{equation}
\end{assumption}

Notice that Assumption~\ref{ass:tail} implies $\E[X^p]<\infty$ for any $0<p<r$, but $\E[X^r]=\infty$.
No condition is imposed on the direction of $\xi$ given $X$.

For example, let $\xi=Y-\E[Y]$, where
\[
  \Prob(Y=2^k)=(1-2^{-r})2^{-rk},\qquad k=0,1,\ldots
\]
Then $\E[Y]<\infty$ and $\Prob(Y>x)=2^{-r(k+1)}$ for $2^k\le x<2^{k+1}$.
For large $x$, $\Prob(|\xi|>x)=\Prob(Y>x+\E[Y])=\Theta(x^{-r})$.
Thus Assumption~\ref{ass:tail} allows discrete noise for which all sufficiently large observations are positive.

\begin{theorem}\label{thm:tail}
Suppose Assumptions~\ref{ass:smooth}--\ref{ass:iid} and~\ref{ass:tail} hold.
Fix the noise distribution.
For all sufficiently large $T$, we have
\begin{equation}
  c T^{1/r-1}\log T\le \sup_f\E[G_T]
       \le C T^{1/r-1}\log T ,
  \label{eq:tail-bound}
\end{equation}
where the supremum is over functions satisfying Assumptions~\ref{ass:smooth} and~\ref{ass:gap} for given $L>0$ and $\Delta_f\ge0$.
For every fixed $f$, $G_T\to0$ almost surely.

There is a single such function $f$ for which, along a deterministic sequence $T_j\to\infty$,
\begin{align}
  \E[G_{T_j}]&\ge c T_j^{1/r-1}\log T_j ,
       \label{eq:tail-fixed}\\
  \limsup_{j\to\infty}\frac{G_{T_j}}{T_j^{1/r-1}\log T_j}
       &\ge c\quad\text{almost surely}.
       \label{eq:tail-as}
\end{align}
For every fixed $f$, there is also a deterministic sequence $n_j\to\infty$ such that
\begin{equation}
 \frac{G_{n_j}}{n_j^{1/r-1}\log n_j}\longrightarrow0
       \quad\text{almost surely and in expectation}.
 \label{eq:tail-small}
\end{equation}
\end{theorem}

By \eqref{eq:tail-fixed}, the logarithmic factor in \eqref{eq:tail-bound} cannot be removed even if the constant in the upper bound is allowed to depend on $f$.
On the other hand, \eqref{eq:tail-small} shows that a single function cannot attain the lower bound for all sufficiently large $T$.

For $1<r<6/5$, none of the finite moments of $X$ meet the requirement of Corollary~\ref{cor:p}, but we still have convergence.
In the above example, $M(X)=X$ for all sufficiently large $X$, so even the two moment conditions in Theorem~\ref{thm:main} cannot give this result.
We explain the main difference below.

\textbf{Upper bound.}
Under Assumption~\ref{ass:tail}, we have $V(a)=\Theta(a^{-r})$ for large $a$.
Hence, Lemma~\ref{lem:A} implies $\E_i^z[A_{t-1}^{-q}]\le C_q t^{-q/r}$.
Moreover,
\begin{align*}
 u(a)&\le\frac{1}{a^2}\E[X^3\ind_{\{X\le a\}}]+\E[X\ind_{\{X>a\}}]\\
 &\le C a^{1-r}.
\end{align*}
As a result, the bound in \eqref{eq:bias-sum} improves to
\[
 C\sum_{t=1}^T t^{1/r-2}\le C',
\]
which is independent of $T$.
The logarithmic factor comes from the last term of \eqref{eq:smoothstep}.

\begin{figure}[t]
\centering
\begin{tikzpicture}[x=0.9cm,y=0.95cm,>=Stealth,font=\small]
  \draw[->,thin] (-.13,0)--(8.15,0) node[below left] {$x$};
  \draw[->,thin] (0,-.06)--(0,3.70) node[left] {$f(x)$};
  \draw[curveblue,very thick] (.09,.62)--(.32,.49);
  \foreach \i in {0,1,2,3,4}{
    \begin{scope}[shift={({.32+.83*\i},{.49+.42*\i})}]
      \draw[very thick,curvered] (0,0)
        .. controls (.11,-.062) and (.18,.76) .. (.34,.69);
      \draw[very thick,curveblue] (.34,.69)--(.83,.42);
    \end{scope}
  }
  \draw[very thick,curveteal] (4.47,2.59)
         .. controls (4.58,2.529) and (4.65,2.51) .. (4.81,2.48)
         --(7.17,2.036)
         .. controls (7.32,2.008) and (7.36,2.00) .. (7.50,1.923)
         --(7.97,1.664);
  \draw[densely dashed,gray] (4.47,.01)--(4.47,2.57) (4.81,.01)--(4.81,2.46) (7.17,.01)--(7.17,2.01);
  \draw[<->] (.38,.29)--(4.41,.29) node[midway,fill=white,inner sep=1.8pt] {$\Theta(\log T)$ increases};
  \draw[<->] (4.85,.29)--(7.12,.29) node[midway,fill=white,inner sep=1.8pt] {$L_j$};
  \draw[->,curveblue,line width=.75pt] (1.53,1.70) to[bend left=30] (2.44,2.18);
  \draw[->,curveteal,line width=.75pt] (5.18,2.59)--(6.57,2.33);
  \node[curveblue,align=center] at (1.59,2.92) {One large\\observation};
  \node[curveteal] at (6.12,2.92) {$f'=-w_j$};
\end{tikzpicture}
\caption{A simple sketch of the objective function used to prove the lower bound in Theorem~\ref{thm:tail} for $d=1$. Large observations help the iterate cross the short increasing intervals. The long decreasing interval has slope $-w_j$ and length $L_j$. The sketch is not drawn to scale.}
\label{fig:tail}
\end{figure}
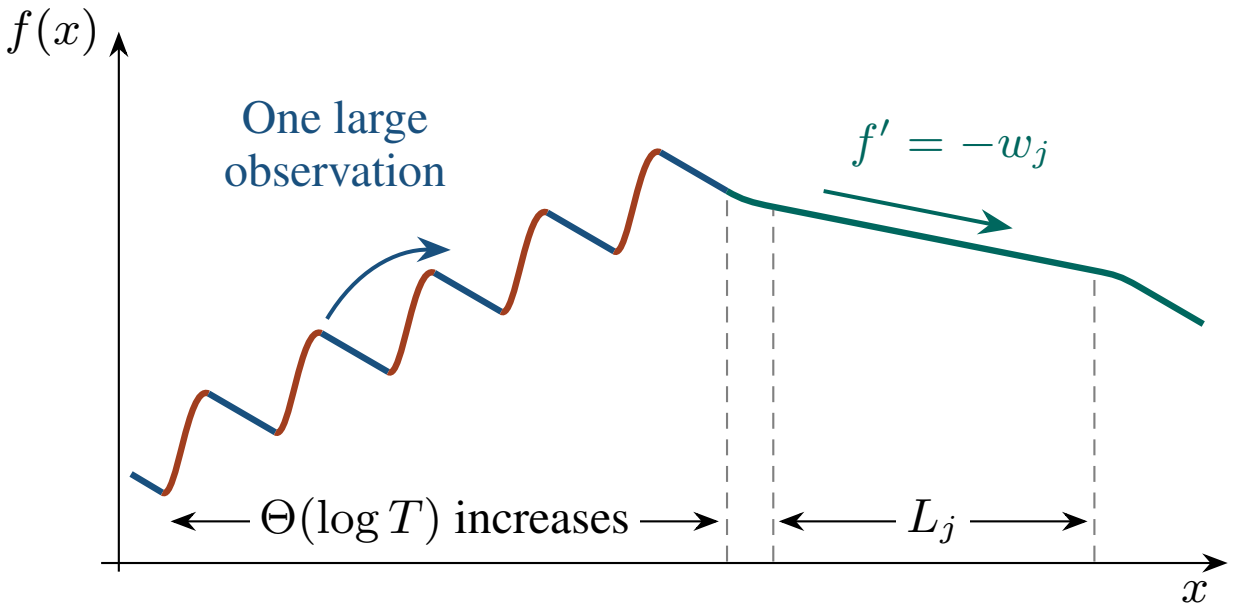

\textbf{Lower bound.}
To show that this factor is necessary, we use a function with a sequence of small increases, followed by a long interval with a small negative derivative. See Figure~\ref{fig:tail}.
A related construction for Adam is given by \citet[Appendix~E.6]{jin2027heavy}, where the noise is chosen according to the progress of the algorithm.
Here the distribution of $\xi$ is given in advance and can even be symmetric.

For $n=2^k$, the probability of observing a sample of order $n^{1/r}$ between iterations $n$ and $2n-1$ is bounded away from zero.
We show that with constant probability, $\Theta(\log T)$ such intervals contain a large observation that moves the iterate in the same direction along a suitably chosen coordinate.
Each of these observations can help the iterate cross a short increasing part.
By controlling the movement in the opposite direction, we obtain an increase of order $\log T$ in the function value.
On the long interval with slope $-w_j$, the expected distance traveled due to the gradient in $T$ iterations is at most $Cw_j T^{1-1/r}$.
Hence we can take $w_j^2$ of order $T^{1/r-1}\log T$ and still keep the function bounded from below.
Appendix~\ref{app:tails} gives the details.

\section{Comparison with Coordinatewise AdaGrad}
\label{sec:coordinate}

A natural question is whether Theorem~\ref{thm:main} still holds if we use a different learning rate for each coordinate.
For $k=1,\ldots,d$, coordinatewise AdaGrad updates
\begin{equation}
 A_{t,k}^2=A_{t-1,k}^2+g_{t,k}^2,\qquad
 x_{t+1,k}=x_{t,k}-\frac{\eta g_{t,k}}{A_{t,k}},
 \label{eq:coord}
\end{equation}
where $A_{0,k}=A_0$.
For Adam, \citet{kim2026coordinate} study the effect of using different offsets across coordinates.
Here we use a common $A_0$ and keep Assumption~\ref{ass:moment} unchanged. In particular, $M(X)$ still conditions on the norm of the entire noise vector.

\begin{theorem}\label{thm:coord}
Let $d\ge2$ be fixed and suppose Assumptions~\ref{ass:smooth}--\ref{ass:moment} hold.
Define $s'=1+p(1-1/s)$.
Then coordinatewise AdaGrad in \eqref{eq:coord} guarantees \eqref{eq:converges} for every fixed problem if and only if
\begin{equation}
       \frac1p+\frac2{s'}\le\frac52 .
       \label{eq:coordcond}
\end{equation}
At equality, the convergence can be arbitrarily slow as in \eqref{eq:slow}.
When \eqref{eq:coordcond} is violated, there exists a fixed problem satisfying both \eqref{eq:osc-exp} and \eqref{eq:osc-path}.
The upper bounds in Theorem~\ref{thm:upper} and the optimal powers in Theorem~\ref{thm:power} hold with $s$ replaced by $s'$. Two coordinates suffice for the lower bounds.
\end{theorem}

When $s=p$, we have $s'=p$. Thus both methods have the same threshold $6/5$ under a single moment condition.
When $s>p$, we have $p<s'<s$.
For example, let $p=8/7$ and $s=5/4$. Then
\[
 \frac1p+\frac2s=\frac52-\frac1{40},\qquad
 \frac1p+\frac2{s'}=\frac52+\frac1{344}.
\]
By Theorems~\ref{thm:upper} and~\ref{thm:coord}, there is a two-dimensional problem on which $G_T=o(T^{-1/40})$ almost surely and in expectation for AdaGrad-Norm, while \eqref{eq:osc-exp} and \eqref{eq:osc-path} hold for coordinatewise AdaGrad.
We can even run the two algorithms with the same sequence of samples.

To see where $s'$ comes from, consider the first coordinate $\xi^{(1)}$ of the noise.
For any $R>0$, by conditioning on $X$,
\begin{align*}
 \left|\E[\xi^{(1)}\ind_{\{X>R\}}]\right|
 &\le\E[\|M(X)\|\ind_{\{X>R\}}]\\
 &\le C\Prob(X>R)^{1-1/s}\\
 &\le C R^{-p(1-1/s)}=C R^{1-s'} .
\end{align*}
We use this bound to control the bias in each coordinate.

For the lower bound, suppose that given $X=a$ the possible noise values are $(a,0)$, $(0,a)$ and $(0,-a)$.
If the last two values are equally likely, then
\[
 \|M(a)\|=a\Prob(\xi=(a,0)\mid X=a).
\]
We keep the unconditional probability of $(a,0)$ fixed and move equal amounts of probability from a different radius to $(0,a)$ and $(0,-a)$.
This reduces $\|M(a)\|$. The additional observations give zero noise in the first coordinate.
Appendix~\ref{app:coord} gives the details.

\bibliographystyle{plainnat}
\bibliography{references}

@article{duchi2011adaptive,
  author  = {Duchi, John and Hazan, Elad and Singer, Yoram},
  title   = {Adaptive Subgradient Methods for Online Learning and Stochastic Optimization},
  journal = {Journal of Machine Learning Research},
  volume  = {12},
  number  = {61},
  pages   = {2121--2159},
  year    = {2011}
}

@inproceedings{ward2019adagrad,
  author    = {Ward, Rachel and Wu, Xiaoxia and Bottou, L{\'e}on},
  title     = {{AdaGrad} Stepsizes: Sharp Convergence over Nonconvex Landscapes},
  booktitle = {Proceedings of the 36th International Conference on Machine Learning},
  pages     = {6677--6686},
  year      = {2019}
}

@inproceedings{faw2022power,
  author    = {Faw, Matthew and Tziotis, Isidoros and Caramanis, Constantine and
               Mokhtari, Aryan and Shakkottai, Sanjay and Ward, Rachel},
  title     = {The Power of Adaptivity in {SGD}: Self-Tuning Step Sizes with
               Unbounded Gradients and Affine Variance},
  booktitle = {Proceedings of the 35th Conference on Learning Theory},
  pages     = {313--355},
  year      = {2022}
}

@inproceedings{wang2023convergence,
  author    = {Wang, Bohan and Zhang, Huishuai and Ma, Zhiming and Chen, Wei},
  title     = {Convergence of {AdaGrad} for Non-convex Objectives:
               Simple Proofs and Relaxed Assumptions},
  booktitle = {Proceedings of the 36th Conference on Learning Theory},
  pages     = {161--190},
  year      = {2023}
}

@article{jin2024stability,
  author  = {Jin, Ruinan and Wang, Xiaoyu and Wang, Baoxiang},
  title   = {Stability and Convergence Analysis of {AdaGrad} for Non-convex
             Optimization via Novel Stopping Time-Based Techniques},
  journal = {arXiv preprint arXiv:2409.05023},
  year    = {2024}
}

@inproceedings{puchkin2024breaking,
  author    = {Puchkin, Nikita and Gorbunov, Eduard and Kutuzov, Nikolay and Gasnikov, Alexander},
  title     = {Breaking the Heavy-Tailed Noise Barrier in Stochastic Optimization Problems},
  booktitle = {Proceedings of the 27th International Conference on Artificial Intelligence and Statistics},
  pages     = {856--864},
  year      = {2024}
}

@inproceedings{liu2026can,
  author    = {Liu, Zijian},
  title     = {Can Adaptive Gradient Methods Converge under Heavy-Tailed Noise?
               {A} Case Study of {AdaGrad}},
  booktitle = {Proceedings of the 43rd International Conference on Machine Learning},
  pages     = {75479--75506},
  year      = {2026}
}

@article{yu2026problem,
  author  = {Yu, Dingzhi and Tao, Hongyi and Wan, Yuanyu and Luo, Luo and Zhang, Lijun},
  title   = {Open Problem: Is {AdamW} Effective Under Heavy-Tailed Noise?},
  journal = {arXiv preprint arXiv:2606.23676},
  year    = {2026}
}

@article{kim2026coordinate,
  author  = {Kim, Jeonseong and Fan, Chenglin},
  title   = {Coordinatewise Epsilon for {Adam} under Heavy-Tailed Noise},
  journal = {arXiv preprint arXiv:2611.09596},
  year    = {2026}
}

@inproceedings{jin2027heavy,
  author    = {Jin, Ruinan and Zhou, Hao and Bai, Xuefeng and Wang, Zhiyong},
  title     = {The Heavy Tail Behavior of {Adam}: Sharp Rates and a Phase Transition at {$p=6/5$}},
  booktitle = {Proceedings of the 15th International Conference on Learning Representations},
  year      = {2027},
  note      = {arXiv:2612.33258}
}

\clearpage
\appendix

\numberwithin{equation}{section}

\section{Proof of Theorem~\ref{thm:upper}}
\label{app:upper}

We first prove the three lemmas in Section~\ref{sec:analysis}.
Recall that $\E_t$ averages over the sample drawn after $x_t$ and $A_{t-1}$ are determined.
Under $\E_i^z$, we set $\xi_i=z$, draw all the other samples as before, and run \eqref{eq:agn} starting from $x_1$.
We denote the corresponding probability by $\Prob_i^z$.
Thus, $x_i$ is unchanged, while $A_i,x_{i+1},A_{i+1},\ldots$ are computed with the new sample.
Bounds up to time $T$ under the original distribution follow by taking $i>T$.
We use $c,C$ for positive constants independent of $T,i,z$. Their values may change from line to line.
The purpose of fixing one sample is to bound the product $U_T W_T$ in \eqref{eq:transfer}. We return to this product in Appendix~\ref{app:unweight}.

\subsection{Proof of Lemma~\ref{lem:drift}}
\label{app:drift}

Fix $a=A_{t-1}$ and write $\mu=\mu_t$ and $m=\|\mu\|$.
Direct calculation gives
\begin{align}
 \nabla Q_a(y)
 &=\frac{I}{\sqrt{a^2+\|y\|^2}}
   -\frac{yy^\top}{(a^2+\|y\|^2)^{3/2}},\notag\\
 \frac{a^2}{(a^2+\|y\|^2)^{3/2}} I
 &\preceq \nabla Q_a(y)\preceq\frac{1}{a}I .
 \label{eq:jac}
\end{align}
Take $R>0$ such that $\Prob(X\le R)\ge 1/2$.
When $\|\xi_t\|\le R$ and $0\le v\le a/(a+m)$, we have
\[
 \|\xi_t+v\mu\|\le R+a\le (1+R/A_0)a.
\]
Using the lower bound in \eqref{eq:jac} on this event and its nonnegativity elsewhere, we obtain
\begin{align*}
 \E_t\ip{\mu}{Q_a(\mu+\xi_t)-Q_a(\xi_t)}
 &=\E_t\int_0^1\mu^\top\nabla Q_a(\xi_t+v\mu)\mu\,dv\\
 &\ge\Prob(X\le R)\int_0^{a/(a+m)}
   \frac{m^2}{a[1+(1+R/A_0)^2]^{3/2}}\,dv\\
 &\ge c_0\frac{m^2}{a+m}.
\end{align*}
It follows from the definition of $u(a)$ in \eqref{eq:bias} that
\begin{equation}
 \E_t\ip{\mu}{Q_a(\mu+\xi_t)}
 \ge c_0\frac{m^2}{a+m}-\frac{m u(a)}{a}.
 \label{eq:inner-1}
\end{equation}

Let $K=1+8\E[X]/A_0$.
If $m\le Ka$, by Young's inequality,
\begin{align*}
 \frac{m u(a)}{a}
 &\le\frac{c_0m^2}{2(a+m)}
     +\frac{(a+m)u(a)^2}{2c_0 a^2}\\
 &\le\frac{c_0m^2}{2(a+m)}+\frac{(1+K)u(a)^2}{2c_0a}.
\end{align*}
Substituting this inequality into \eqref{eq:inner-1} proves \eqref{eq:descent} in this case.

If $m>Ka$, we compare the normalized vectors directly.
For any nonzero vectors $v,w$,
\[
 \left\|\frac{v}{\|v\|}-\frac{w}{\|w\|}\right\|
 \le \frac{|\|w\|-\|v\||}{\|w\|}+\frac{\|v-w\|}{\|w\|}
 \le \frac{2\|v-w\|}{\|w\|}.
\]
Taking $v=(a,\mu+\xi_t)$ and $w=(a,\mu)$ gives
\begin{equation}
 \|Q_a(\mu+\xi_t)-Q_a(\mu)\|
 \le 2\min\left\{1,\frac{\|\xi_t\|}{\sqrt{a^2+m^2}}\right\}.
 \label{eq:Qdiff}
\end{equation}
As $m^2/(a+m)\ge m/2\ge 4\E[X]$, we have
\begin{align*}
 \E_t\ip{\mu}{Q_a(\mu+\xi_t)}
 &\ge \frac{m^2}{\sqrt{a^2+m^2}}
      -\frac{2m\E[X]}{\sqrt{a^2+m^2}}\\
 &\ge \frac{m^2}{a+m}-2\E[X]\ge\frac{m^2}{2(a+m)} .
\end{align*}
Combining the two cases completes the proof.

\subsection{Proof of Lemma~\ref{lem:A}}
\label{app:inverse}

The terms $\|g_t\|^2$ in the denominator are dependent.
We first derive a bound which holds for every possible value of $\grad(x_t)$.
Let $\xi'$ be an independent copy of $\xi$. For $v\ge A_0$, define
\[
 h_v(y)=\min\{1,\|y\|^2/v^2\},\qquad
 V_0(v)=\E[h_v(\xi-\xi')].
\]
Since the noise is centered and $\Prob(X>0)>0$, it is not constant.
Thus $V_0(A_0)>0$. For any $w\in\R^d$,
\begin{align}
 V_0(v)&\ge \frac{A_0^2}{v^2}V_0(A_0),\notag\\
 V_0(v)&\le 2\E[h_v(w+\xi)]+2\E[h_v(w+\xi')]
          =4\E[h_v(w+\xi)].
 \label{eq:symshift}
\end{align}
For the first inequality, use $h_v(y)\ge (A_0/v)^2 h_{A_0}(y)$.
For the second one, apply $\|y-y'\|^2\le2\|y\|^2+2\|y'\|^2$ with $y=w+\xi$ and $y'=w+\xi'$ and then truncate at one.
To compare $V$ with $V_0$, use the same $R$ as in Appendix~\ref{app:drift}.
On $\{X>2R,\ \|\xi'\|\le R\}$, we have $\|\xi-\xi'\|\ge X/2$. Hence
\begin{align}
 V(v)
 &\le \frac{4R^2}{v^2}+\E[h_v(\xi)\ind_{\{X>2R\}}]\notag\\
 &\le \frac{4R^2}{v^2}
       +2\E[h_v(\xi)\ind_{\{X>2R,\ \|\xi'\|\le R\}}]\notag\\
 &\le \frac{4R^2}{v^2}+8 V_0(v)\le C V_0(v).
 \label{eq:compareV}
\end{align}

For $j\ne i$, set $w=\grad(x_j)$ before drawing $\xi_j$.
Using $1-\ee^{-x}\ge(1-\ee^{-1})\min\{1,x\}$ for $x\ge0$, we have
\begin{align*}
 \E_j\left[\exp\left(-\frac{\|g_j\|^2}{v^2}\right)\right]
 &\le 1-(1-\ee^{-1})\E_j[h_v(w+\xi_j)]\\
 &\le 1-c V_0(v)\le\exp(-c V_0(v)).
\end{align*}
For $j=i$, the exponential is at most one for any $z$.
Applying Markov's inequality and taking expectations successively from $t-1$ to $1$, we obtain, for $t\ge4$,
\begin{align}
 \Prob_i^z(A_{t-1}\le v)
 &\le \ee\,\E_i^z\left[\exp\left(-\frac{A_{t-1}^2}{v^2}\right)\right]\notag\\
 &\le \ee\,\E_i^z\left[\prod_{j=1}^{t-1}
               \exp\left(-\frac{\|g_j\|^2}{v^2}\right)\right]\notag\\
 &\le \exp\left(1-c(t-2)V_0(v)\right)
 \le \exp\left(1-c't\big(V(v)+v^{-2}\big)\right),
 \label{eq:laplace}
\end{align}
where the last inequality follows from \eqref{eq:symshift} and \eqref{eq:compareV}.
In the product, all factors up to iteration $j-1$ have been determined before we take the expectation over $\xi_j$.
Thus we can apply the same bound at each iteration except $i$, although the factors are dependent.

The function $V$ is continuous and nonincreasing, and tends to zero as $v\to\infty$.
For $0<y<tV(A_0)$, choose $v$ such that $V(v)=y/t$.
By \eqref{eq:laplace},
\[
 \Prob_i^z(t V(A_{t-1})>y)\le \Prob_i^z(A_{t-1}\le v)\le \ee^{1-c'y}.
\]
For $y\ge tV(A_0)$, the probability on the left hand side is zero.
Similarly, by taking $v=\sqrt{t/y}$ when $v\ge A_0$, we have
$\Prob_i^z(t/A_{t-1}^2>y)\le \ee^{1-c'y}$.
For either of the two random variables $Y=tV(A_{t-1})$ and $Y=t/A_{t-1}^2$,
\[
  \E_i^z[Y^q]=\int_0^\infty qy^{q-1}\Prob_i^z(Y>y)\,dy
  \le\int_0^\infty qy^{q-1}\ee^{1-c'y}\,dy<\infty.
\]
Applying this bound with powers $q$ and $q/2$, respectively, and using $A_{t-1}\ge A_0$ for $t<4$ proves the lemma.

\subsection{Proof of Lemma~\ref{lem:weight}}
\label{app:weight}

We use the notation
\[
  w_t=\frac{m_t^2}{A_{t-1}+m_t},\qquad
  B_t=\frac{u(A_{t-1})^2}{A_{t-1}},\qquad Z_t=\frac{\|g_t\|^2}{A_t^2}.
\]
We prove a slightly more general result to be used again in Appendix~\ref{app:tails}.
Suppose $\E[X^p]<\infty$ for some $1<p\le2$, and $H(T)\ge\log(\ee T)$ is nondecreasing and satisfies
\begin{equation}
    \sum_{t=1}^T\big(\E_i^z[B_t^2]\big)^{1/2}\le C H(T)
       \quad\text{for all }i,z.
    \label{eq:Hreq}
\end{equation}
We will show that $\E_i^z[W_T^2]\le C H(T)^2$.
For Assumption~\ref{ass:moment}, when $\Prob(X>0)>0$, \eqref{eq:bias}, the Cauchy--Schwarz inequality and Lemma~\ref{lem:A} give
\begin{align}
 \big(\E_i^z[B_t^2]\big)^{1/2}
 &\le C\left(\E_i^z\left[V(A_{t-1})^{4-4/s} A_{t-1}^{-2}\right]\right)^{1/2}\notag\\
 &\le C\left(\E_i^z[V(A_{t-1})^{8-8/s}]\right)^{1/4}
       \left(\E_i^z[A_{t-1}^{-4}]\right)^{1/4}
 \le C t^{2/s-5/2}.
 \label{eq:Bt}
\end{align}
If $\xi=0$ almost surely, $u(a)=0$ for all $a$.
Thus in both cases we can take $H(T)$ to be a constant multiple of $H_s(T)$, since
\[
  \sum_{t=1}^T t^{2/s-5/2}+\log(\ee T)\le C_s H_s(T).
\]

\paragraph{Bounding the sum of squared steps.}
It is important to exclude the fixed sample from the logarithm below.
Since $Z_i\le1$, we have
\begin{align}
 \sum_{t=1}^T Z_t
 &\le 1+\sum_{\substack{t\le T\\t\ne i}}
   \frac{\|g_t\|^2}{A_0^2+\sum_{j\le t,\,j\ne i}\|g_j\|^2}\notag\\
 &\le 1+\log\left(1+\frac{\sum_{t\le T,\,t\ne i}\|g_t\|^2}{A_0^2}\right),
 \label{eq:Zlog}
\end{align}
where we use $x/(b+x)\le\log(b+x)-\log b$ for $b>0$ and $x\ge0$.
We only remove $\|g_i\|^2$ from the partial sums in \eqref{eq:Zlog}.
All later gradients are still evaluated on the trajectory obtained with $\xi_i=z$.

By smoothness,
\[
 f_*\le f(x-\grad(x)/L)
 \le f(x)-\frac{\|\grad(x)\|^2}{L}+\frac{L}{2}\frac{\|\grad(x)\|^2}{L^2}
 =f(x)-\frac{\|\grad(x)\|^2}{2L}.
\]
Thus $\|\grad(x)\|^2\le2L(f(x)-f_*)$.
Also, $\|x_{t+1}-x_t\|\le\eta$. Hence
\begin{align}
 m_t&\le m_1+L\|x_t-x_1\|\le\sqrt{2L\Delta_f}+L\eta(t-1),\notag\\
 \E_i^z\left[\sum_{t\le T,\,t\ne i}\|g_t\|\right]
 &\le T\big(\sqrt{2L\Delta_f}+L\eta T+\E[X]\big).
 \label{eq:glog}
\end{align}
For $x\ge0$, $\log(1+x^2)\le 2\log(\ee+x)$ and
\[
 \frac{d^2}{dx^2}\log^2(\ee+x)=\frac{2[1-\log(\ee+x)]}{(\ee+x)^2}\le0 .
\]
Using \eqref{eq:Zlog}, Jensen's inequality and \eqref{eq:glog}, we obtain
\begin{align}
 \E_i^z\left[\left(\sum_{t=1}^T Z_t\right)^2\right]
 &\le C\E_i^z\left[\log^2\left(\ee+\frac{1}{A_0}
                     \sum_{t\le T,\,t\ne i}\|g_t\|\right)\right]\notag\\
 &\le C\log^2\left(\ee+\frac{T}{A_0}
                  \left(\sqrt{2L\Delta_f}+L\eta T+\E[X]\right)\right)\notag\\
 &\le C\log^2(\ee T).
 \label{eq:Z2}
\end{align}

\paragraph{Bounding the contribution of the fixed sample.}
For $t\ne i$, define
\[
   N_t=\ip{\mu_t}{Q_{A_{t-1}}(g_t)}
           -\E_t\ip{\mu_t}{Q_{A_{t-1}}(g_t)}.
\]
By \eqref{eq:smoothstep} and Lemma~\ref{lem:drift},
\begin{equation}
 c\eta w_t\le f(x_t)-f(x_{t+1})+C\eta B_t+
               \frac{L\eta^2}{2}Z_t-\eta N_t,\qquad t\ne i .
 \label{eq:sumstep}
\end{equation}
If $i\le T$, summing up to $i-1$, dropping the nonnegative terms on the left and taking expectation yield
\begin{align}
 \E_i^z[m_i^2]
 &\le 2L\E_i^z[f(x_i)-f_*]\notag\\
 &\le 2L\left(\Delta_f+C\eta\sum_{t<i}\E_i^z[B_t]
                         +\frac{L\eta^2}{2}\E_i^z\left[\sum_{t<i}Z_t\right]\right)
 \le C H(T).
 \label{eq:mi}
\end{align}
Here $\E_i^z[N_t]=0$ for $t<i$, and the last step uses \eqref{eq:Hreq} and \eqref{eq:Z2}.
At the fixed iteration, $w_i\le m_i$ and $|\ip{\mu_i}{Q_{A_{i-1}}(g_i)}|\le m_i$.
Thus, by \eqref{eq:smoothstep},
\[
  c\eta w_i\le f(x_i)-f(x_{i+1})+(1+c)\eta m_i+\frac{L\eta^2}{2}Z_i .
\]
Adding this inequality to \eqref{eq:sumstep} for $t\le T$, $t\ne i$, gives
\begin{equation}
 c W_T\le \frac{\Delta_f}{\eta}
  +C\sum_{t=1}^T B_t+(1+c)m_i+\frac{L\eta}{2}\sum_{t=1}^T Z_t
  -\sum_{t\le T,\,t\ne i}N_t .
 \label{eq:energy}
\end{equation}
For $i>T$, the same inequality holds without $m_i$.
Taking expectation in \eqref{eq:energy} and using \eqref{eq:Hreq}, \eqref{eq:Z2} and \eqref{eq:mi}, we obtain
\begin{equation}
    \E_i^z[W_T]\le C H(T).
    \label{eq:W1}
\end{equation}

\paragraph{Bounding the second moment.}
For $t\ne i$, let $a=A_{t-1}$. Using \eqref{eq:Qdiff} and $\min\{1,x^2\}\le x^p$ for $x\ge0$, we have
\begin{align*}
 \E_t[N_t^2]
 &\le \E_t\left[\ip{\mu_t}{Q_a(g_t)-Q_a(\mu_t)}^2\right]\\
 &\le 4m_t^2 \E_t\left[\min\left\{1,\frac{\|\xi_t\|^2}{a^2+m_t^2}\right\}\right]\\
 &\le \frac{4m_t^2\E[X^p]}{(a^2+m_t^2)^{p/2}}
 \le C\frac{m_t^2}{a+m_t}=Cw_t ,
\end{align*}
where the last inequality uses $a\ge A_0>0$.
For $j<t$ with $j,t\ne i$, we have $\E_i^z[N_jN_t]=\E_i^z[N_j\E_t[N_t]]=0$.
Hence by \eqref{eq:W1},
\[
 \E_i^z\left[\left(\sum_{t\le T,\,t\ne i}N_t\right)^2\right]
 =\sum_{t\le T,\,t\ne i}\E_i^z[N_t^2]\le C\E_i^z[W_T]\le C H(T).
\]
Finally, the right hand side of \eqref{eq:energy} is at least $cW_T\ge0$.
Taking the $L^2$ norm on both sides and applying the triangle inequality, we obtain, for $i\le T$,
\begin{align}
  c\big(\E_i^z[W_T^2]\big)^{1/2}
  &\le \frac{\Delta_f}{\eta}+C\sum_{t=1}^T(\E_i^z[B_t^2])^{1/2}
          +(1+c)(\E_i^z[m_i^2])^{1/2}\notag\\
  &\quad+\frac{L\eta}{2}\left(\E_i^z\left[\left(\sum_{t=1}^T Z_t\right)^2\right]\right)^{1/2}
     +\left(\E_i^z\left[\left(\sum_{t\le T,\,t\ne i}N_t\right)^2\right]\right)^{1/2}\notag\\
  &\le C\left(1+\sum_{t=1}^T(\E_i^z[B_t^2])^{1/2}
                +\sqrt{H(T)}+\log(\ee T)+\sqrt{H(T)}\right)\notag\\
  &\le C H(T).
  \label{eq:Wfinal}
\end{align}
For $i>T$, we simply remove the term involving $m_i$. Taking $H(T)=C_s H_s(T)$ completes the proof of Lemma~\ref{lem:weight}.

\subsection{Removing the weights}
\label{app:unweight}

We first give the details of \eqref{eq:transfer}. Since $m_t^2\le\sum_{i=1}^T m_i^2=TG_T$,
\begin{align*}
 T G_T
 &=\sum_{t=1}^T (A_{t-1}+m_t)w_t
 \le (A_T+\sqrt{TG_T})W_T,\\
 A_T
 &\le A_0+\left(\sum_{t=1}^T\|\mu_t+\xi_t\|^2\right)^{1/2}
 \le A_0+\sqrt{TG_T}+U_T .
\end{align*}
Using $2\sqrt{TG_T}W_T\le TG_T/2+2W_T^2$, we obtain
\begin{equation}
   TG_T\le 2A_0 W_T+2 U_T W_T+4W_T^2 .
   \label{eq:Gdet}
\end{equation}

For any nonnegative measurable function $h$ and $q\in\{1,2\}$, we first fix $\xi_i=z$ and take expectation over all the other samples. Then
\begin{align}
 \E[h(X_i)W_T^q]
 &=\int_{\R^d}h(\|z\|)\E_i^z[W_T^q]\,d\Prob_\xi(z)
 \le C H_s(T)^q \E[h(X)] ,
 \label{eq:resample}
\end{align}
where $\Prob_\xi$ denotes the distribution of $\xi$.
The inequality follows from Lemma~\ref{lem:weight}.
In particular, we do not need $W_T$ to be independent of $\xi_i$.

Let $b=T^{1/p}$ and split $U_T$ as
\[
 U_T\le U_T^{(1)}+U_T^{(2)},\qquad
 U_T^{(1)}=\left(\sum_{i=1}^T X_i^2\ind_{\{X_i\le b\}}\right)^{1/2},\qquad
 U_T^{(2)}=\sum_{i=1}^T X_i\ind_{\{X_i>b\}}.
\]
Applying \eqref{eq:resample} to each term in the two sums, we have
\begin{align}
 \E\left[\left(\frac{U_T^{(1)}W_T}{bH_s(T)}\right)^2\right]
 &=\frac{\sum_{i=1}^T \E[X_i^2\ind_{\{X_i\le b\}}W_T^2]}{b^2H_s(T)^2}
 \le C\frac{T}{b^2}\E[X^2\ind_{\{X\le b\}}]\le C\E[X^p],
 \label{eq:small}\\
 \E\left[\frac{U_T^{(2)}W_T}{bH_s(T)}\right]
 &=\frac{\sum_{i=1}^T \E[X_i\ind_{\{X_i>b\}}W_T]}{bH_s(T)}
 \le C\frac{T}{b}\E[X\ind_{\{X>b\}}]\le C\E[X^p].
 \label{eq:large}
\end{align}
For the last inequalities, we use $X^2\le b^{2-p}X^p$ when $X\le b$ and $X\le b^{1-p}X^p$ when $X>b$.
The remaining terms of \eqref{eq:Gdet} satisfy
\begin{equation}
 \frac{\E[W_T+W_T^2]}{b H_s(T)}
 \le C\frac{1+H_s(T)}{T^{1/p}} .
 \label{eq:residual}
\end{equation}
Since $2/s-3/2<1/2\le1/p$, the right hand side is bounded.
By the Cauchy--Schwarz inequality and \eqref{eq:small}--\eqref{eq:large},
\begin{align*}
 \frac{\E[U_T W_T]}{bH_s(T)}
 &\le\left(\E\left[\left(\frac{U_T^{(1)}W_T}{bH_s(T)}\right)^2\right]\right)^{1/2}
       +\E\left[\frac{U_T^{(2)} W_T}{bH_s(T)}\right]\\
 &\le C\left((\E[X^p])^{1/2}+\E[X^p]\right).
\end{align*}
Substituting this inequality and \eqref{eq:residual} into \eqref{eq:Gdet}, we obtain
\[
  \E[G_T]\le C\frac{bH_s(T)}{T}=C T^{1/p-1}H_s(T).
\]

Next, suppose $1<p<2$.
For each $x>0$, we bound two geometric sums as follows.
\begin{align}
 \sum_{k=0}^\infty 2^{k(1-2/p)}x^2\ind_{\{x\le 2^{k/p}\}}
 &=x^2\sum_{k\ge0:\,2^k\ge x^p}2^{k(1-2/p)}
 \le C_p x^p,\notag\\
 \sum_{k=0}^\infty 2^{k(1-1/p)}x\ind_{\{x>2^{k/p}\}}
 &=x\sum_{k\ge0:\,2^k<x^p}2^{k(1-1/p)}
 \le C_p x^p .
 \label{eq:dyadic}
\end{align}
Indeed, in the first sum the largest term is the first one and is at most $x^2(x^p)^{1-2/p}=x^p$.
In the second sum the largest term, if any, is at most $x(x^p)^{1-1/p}=x^p$.
The inequalities also hold at $x=0$.

Taking expectation with $x=X$ in \eqref{eq:dyadic} and using the middle bounds in \eqref{eq:small} and \eqref{eq:large}, we obtain
\begin{align*}
 \sum_{T=1,2,4,\ldots}\E\left[\left(\frac{U_T^{(1)}W_T}{T^{1/p}H_s(T)}\right)^2\right]
 &\le C_p\E[X^p]<\infty,\\
 \sum_{T=1,2,4,\ldots}\E\left[\frac{U_T^{(2)}W_T}{T^{1/p}H_s(T)}\right]
 &\le C_p\E[X^p]<\infty.
\end{align*}
The right hand side of \eqref{eq:residual} is also summable over these $T$.
Thus each normalized term converges to zero almost surely and in $L^1$ along $T=2^k$.
Here we use the fact that a nonnegative series with finite expectation is finite almost surely, and use the Cauchy--Schwarz inequality for the first series.
By \eqref{eq:Gdet}, the same holds for $TG_T/(T^{1/p}H_s(T))$.

Finally, for $2^k\le T\le 2^{k+1}$, by nonnegativity,
\[
  \frac{TG_T}{T^{1/p}H_s(T)}
  \le \frac{2^{k+1}G_{2^{k+1}}}{2^{k/p}H_s(2^k)}
  \le C\frac{2^{k+1}G_{2^{k+1}}}{2^{(k+1)/p}H_s(2^{k+1})}.
\]
This proves \eqref{eq:little} for the whole sequence.

\subsection{Upper bounds in Theorems~\ref{thm:main} and~\ref{thm:power}}
\label{app:upperconclusion}

When $s<4/3$, $T^{1/p-1}H_s(T)=T^{1/p+2/s-5/2}$. When $s\ge4/3$, it is $T^{1/p-1}\log(\ee T)$.
Hence, \eqref{eq:little} proves \eqref{eq:converges} whenever $p<2$ and \eqref{eq:threshold} holds.
For $p=2$, \eqref{eq:upper} gives $\E[G_T]\le C T^{-1/2}\log(\ee T)$, so $\sum_{k\ge0}\E[G_{2^k}]<\infty$.
Using $G_T\le2G_{2^{k+1}}$ for $2^k\le T\le2^{k+1}$ proves \eqref{eq:converges} in this case as well.

For all $p,s$ in Assumption~\ref{ass:moment}, we have $\E[G_T]\le C T^\gamma\log(\ee T)$, which gives \eqref{eq:power-exp}.
By Markov's inequality, for $k\ge1$,
\[
 \Prob\left(G_{2^k}>(2^k)^\gamma k^3\right)
 \le \frac{\E[G_{2^k}]}{(2^k)^\gamma k^3}\le\frac{C}{k^2}.
\]
By the Borel--Cantelli lemma, almost surely $G_{2^k}\le(2^k)^\gamma k^3$ for all sufficiently large $k$.
The same comparison between consecutive powers of two proves \eqref{eq:power-path}.
If $\|\grad(x)\|\le1$, we also have $G_T\le1$, which gives the claimed upper bounds with $\min\{\gamma,0\}$.

\section{A Bound on the Backward Movement}
\label{app:return}

We first give a common argument for the two constructions in Appendices~\ref{app:example} and~\ref{app:tails}.
Suppose the derivative of a function is a negative constant on a long interval.
If the iterate moves sufficiently far to the right in this interval, we want to ensure that it does not return to the left endpoint at any later time.
A bound for a fixed number of iterations would not be sufficient here.

\paragraph{Choice of parameters in the examples.}
It suffices to prove the lower bounds with $\eta=1$ and an arbitrary fixed $A_0>0$.
Indeed, suppose we run \eqref{eq:agn} on a function $\varphi$ with unit stepsize, noise $\zeta_t$ and initial denominator $A_0/c$.
Let $y_t$ be the resulting iterates.
For any $\eta,c>0$, define
\begin{equation}
 f(x)=\eta c\,\varphi(x/\eta),\qquad
 x_1=\eta y_1,\qquad \xi_t=c\zeta_t .
 \label{eq:scale}
\end{equation}
Then $\grad(x_t)=c\nabla\varphi(y_t)$, the denominator is multiplied by $c$ and $x_t=\eta y_t$ at every iteration, as follows by induction in \eqref{eq:agn}.
In particular, $G_T$ is multiplied by $c^2$.
The smoothness constant and initial gap are multiplied by $c/\eta$ and $\eta c$, respectively.
Both the noise and its conditional mean given its norm are multiplied by $c$.
For the moment examples, we can take $c\le\min\{1,\eta,1/\eta\}$.
For Theorem~\ref{thm:tail}, the distribution of $\xi$ is prescribed, so we carry out the unit stepsize construction with $\zeta=\xi/c$.
This distribution still satisfies Assumption~\ref{ass:tail}.
We can take $c\le\min\{1,\eta L\}$ since the initial gap in that construction is zero.
A translation of the function allows any prescribed initial point.
Also, we can extend a one-dimensional example to any dimension by using the first coordinate for the objective and adding zeros to the noise vector.

\begin{lemma}\label{lem:return}
Suppose $\eta=1$, Assumption~\ref{ass:iid} holds and $\E[X^p]<\infty$ for $1<p\le2$.
Fix a unit vector $e$ and a constant $c_0>0$.
Write $\alpha=1-1/p$.
Consider iterations satisfying
\begin{equation}
 A_{t-1}\ge c_0\sqrt t,\qquad
 b=-\ip{e}{\grad(x_t)}\in[t^{-\alpha/2},t^{1/4}],\qquad
 \|\grad(x_t)\|\le1+b.
 \label{eq:old}
\end{equation}
There is a constant $D_0$ depending only on $p$ such that, for all sufficiently large $N$, with probability at least $1-\sum_{n\ge N}n^{-4}$,
\begin{equation}
     \ip{e}{x_{k+1}-x_n}>-D_0
     \label{eq:return}
\end{equation}
for every interval $[n,k]$ with $n\ge N$ on which \eqref{eq:old} holds at each iteration.
\end{lemma}

\begin{proof}
Let $a=A_{t-1}$ and $d_t=\ip{e}{x_{t+1}-x_t}$.
Since $|d_t|\le1$ and
\[
 y\left(1-\frac{1}{\sqrt{1+y^2}}\right)\le y\min\{1,y^2\}\le y^p
 \quad\text{for all }y\ge0,
\]
on an iteration satisfying \eqref{eq:old} we have
\begin{align}
 \E_t[d_t]
 &=\frac{b}{a}
   +\E_t\left[\frac{\ip{e}{g_t}}{a}
         \left(1-\frac{1}{\sqrt{1+\|g_t\|^2/a^2}}\right)\right]
 \ge\frac{b}{a}-\frac{C(1+b^p)}{a^p},\notag\\
 \E_t[d_t^2]
 &\le\E_t\left[\min\left\{1,\frac{\|g_t\|^2}{a^2}\right\}\right]
 \le\frac{C(1+b^p)}{a^p}.
 \label{eq:d12}
\end{align}
By \eqref{eq:old},
\begin{align}
 \frac{1+b^p}{a^{p-1}b}
 &\le C t^{-(p-1)/2}\left(t^{\alpha/2}+t^{(p-1)/4}\right)\notag\\
 &= C\left(t^{-\alpha(p-1)/2}+t^{-(p-1)/4}\right)
 \le C t^{-\varepsilon},\qquad \varepsilon=\frac{\alpha(p-1)}{2}>0 .
 \label{eq:ratio}
\end{align}

Fix $n\ge N$ and set $\lambda=(\varepsilon/2)\log n$.
For $t\ge n$, let $\widetilde d_t=d_t$ when \eqref{eq:old} holds and $\widetilde d_t=0$ otherwise.
This choice can be made before $\xi_t$ is drawn.
When \eqref{eq:old} holds, by Taylor's formula, \eqref{eq:d12} and \eqref{eq:ratio},
\begin{align*}
 \E_t[\exp(-\lambda d_t)]
 &\le 1-\lambda\E_t[d_t]+\frac{\lambda^2\ee^\lambda}{2}\E_t[d_t^2]\\
 &\le 1-\frac{\lambda b}{a}
       \left[1-C(1+\lambda\ee^\lambda)t^{-\varepsilon}\right]
 \le 1,
\end{align*}
where the last step follows from $(1+\lambda\ee^\lambda)n^{-\varepsilon}\to0$.
Thus $\E_t[\exp(-\lambda\widetilde d_t)]\le1$ in both cases.

Let $P_{n-1}=1$ and $P_k=\exp(-\lambda\sum_{t=n}^k\widetilde d_t)$ for $k\ge n$.
We stop at the first time the sum is at most $-D_0$, or at a deterministic time $m$ if there is no such crossing by $m$.
Denote this time by $\tau$. Since the event $\{\tau\ge k\}$ is known before drawing $\xi_k$,
\begin{align*}
 \E[P_\tau]
 &=1+\sum_{k=n}^m\E\big[\ind_{\{\tau\ge k\}}(P_k-P_{k-1})\big]\\
 &=1+\sum_{k=n}^m\E\big[\ind_{\{\tau\ge k\}}P_{k-1}
         \big(\E_k[\exp(-\lambda\widetilde d_k)]-1\big)\big]\le1 .
\end{align*}
On the event of a crossing, $P_\tau\ge\exp(\lambda D_0)$.
Therefore, taking $D_0=8/\varepsilon$ gives
\[
 \Prob\left(\min_{n\le k\le m}\sum_{t=n}^k\widetilde d_t\le-D_0\right)
 \le\ee^{-\lambda D_0}=n^{-4}.
\]
Letting $m\to\infty$ and taking a union bound over $n\ge N$ proves \eqref{eq:return}, since $\widetilde d_t=d_t$ throughout any interval in the lemma.
\end{proof}

We record two consequences used below.
First, for any nonconstant centered noise there exist $c_0,c_1,C>0$ such that
\begin{equation}
  \Prob\left(A_{t-1}\ge c_0\sqrt t\text{ for all }t\ge N\right)\ge 1-C\ee^{-c_1N}
  \label{eq:Aevent}
\end{equation}
for large $N$.
To prove this, take the fixed value $v=A_0$ in the estimate preceding \eqref{eq:laplace}.
By Markov's inequality and $V_0(A_0)>0$, we have
\begin{align*}
 \Prob(A_{t-1}<c_0\sqrt t)
 &\le \exp(c_0^2t/A_0^2)\E\left[\exp(-A_{t-1}^2/A_0^2)\right]\\
 &\le \exp\left(c_0^2t/A_0^2-c(t-1)V_0(A_0)\right)
 \le C\ee^{-c_1t}
\end{align*}
by choosing $c_0$ sufficiently small.
Summing over $t\ge N$ proves \eqref{eq:Aevent}.

Second, suppose \eqref{eq:return} holds and $A_{t-1}\ge c_0\sqrt t$ for all $t\ge N$. Let $z_t=\ip{e}{x_t}$.
Suppose that for $t\ge n\ge N$, \eqref{eq:old} holds whenever $z_t\in[y-D_0-2,y]$.
If $z_n\ge y$, then
\begin{equation}
 z_t\ge y-D_0-1\qquad\text{for all }t\ge n .
 \label{eq:protected}
\end{equation}
Otherwise, consider the first time the iterate is below $y-D_0-1$ and the last time before it that $z_t\ge y$.
The first step from $z_t\ge y$ has length at most one.
The remaining steps start in $[y-D_0-2,y]$ and have a total displacement less than $-D_0$, which contradicts \eqref{eq:return}.

\section{A Fixed Example for the Two Moment Conditions}
\label{app:example}

In this section, we prove the lower bounds in Theorems~\ref{thm:main} and~\ref{thm:power} for $s<4/3$.
We use a scalar function $f$ and set $\eta=1$ as explained in \eqref{eq:scale}.
To simplify the powers of $T$, write
\begin{equation}
 \alpha=1-\frac1p,\qquad \beta=1-\frac1s,\qquad
 0<\alpha\le\beta<\frac14,\qquad
 \gamma=\frac12-2\beta-\alpha .
 \label{eq:ab}
\end{equation}
Recall Figure~\ref{fig:example}. We want the iterate to move up a sequence of short increasing intervals, cross a local maximum and spend most of the remaining iterations on a decreasing interval.
Our goal is to find two deterministic sequences $n_j$ and $S_j$ such that $G_{n_j}\to0$ and $G_{S_j}\ge(1-o(1))b_j^2$ almost surely, where $-b_j$ is the derivative on the long decreasing interval.
To this end, we first define the noise distribution and the function before drawing any samples.
In Appendix~\ref{app:oldparts} we show how to reach the current part of the function even if the iterate failed to cross an earlier maximum.
Appendices~\ref{app:before}--\ref{app:stay} give the bound on $G_{S_j}$, and Appendix~\ref{app:consequences} gives the bound on $G_{n_j}$.

\subsection{The noise distribution}
\label{app:distribution}

Take an increasing sequence of positive integers $T_j$ such that
\begin{equation}
 \log T_j\ge\exp(j^2),\qquad
 \log T_j\ge\ee^j\log T_{j-1}\quad(j\ge2).
 \label{eq:choose}
\end{equation}
At $\gamma=0$, we will further increase $T_j$ to prove \eqref{eq:slow}.
For $j\ge1$, define
\begin{align}
 K_j&=\lceil\exp(j^6)\rceil,\qquad S_j=K_j^2T_j,\qquad c_j=2^{-j},\notag\\
 H_j&=c_j T_j^{1/p},\qquad P_j=c_j(j^4S_j)^{1/s},\qquad
 R_j=2+\max_{1\le i<j}(H_i+P_i),
 \label{eq:scales}
\end{align}
where the maximum over the empty set is zero.
We expect to see the first sample of magnitude $H_j$ around iteration $T_j$.
For a subsequence of indices $j$, we will use up to $K_j$ such samples to cross a maximum and evaluate $G_T$ at $T=S_j$.
The value $P_j$ is so rare that with high probability it does not appear at all by $S_j$.
The role of $R_j$ is to bound all noise values of index less than $j$.
We will repeatedly use
\begin{equation}
  K_j=T_j^{o(1)},\qquad R_j=T_j^{o(1)},\qquad
  H_j=T_j^{1-\alpha+o(1)},\qquad P_j=T_j^{1-\beta+o(1)}.
  \label{eq:scales-o}
\end{equation}
Here, $d_j=T_j^{v+o(1)}$ means $\log d_j/\log T_j\to v$.
For example, $\log K_j=\cO(j^6)$ and $\log R_j=\cO(1+\log T_{j-1})$, so \eqref{eq:scales-o} follows from \eqref{eq:choose}.

Fix a sufficiently large starting index $j_0$.
At each iteration we independently draw a sample according to the following distribution.
\begin{equation}
 \begin{array}{c|ccccc}
 \text{Value of }\xi & 1/2 &-1/2 & H_j &-H_j &P_j\\ \hline
 \text{Probability} & q/2-m & q/2+m &1/(2T_j)&1/(2T_j)&1/(j^4 S_j)
 \end{array}
 \quad (j\ge j_0),
 \label{eq:noise}
\end{equation}
where the last three columns are included for every $j\ge j_0$ and
\[
 q=1-\sum_{j\ge j_0}\left(\frac{1}{T_j}+\frac{1}{j^4S_j}\right),
 \qquad m=\sum_{j\ge j_0}\frac{P_j}{j^4 S_j}.
\]
The two probabilities at $\pm1/2$ are at least $1/4$ for large $j_0$.
We distinguish the outcomes by column and index, even if two values happen to coincide.
By construction,
\begin{align*}
 \E[\xi]
 &=\frac12(q/2-m)-\frac12(q/2+m)+\sum_{j\ge j_0}\frac{P_j}{j^4 S_j}=0,\\
 \E[|\xi|^p]
 &=2^{-p}q+\sum_{j\ge j_0}\left(\frac{H_j^p}{T_j}+\frac{P_j^p}{j^4 S_j}\right)
 \le 2^{-p}+2\sum_{j\ge j_0}c_j^p\le1 .
\end{align*}
In the second line, $H_j^p/T_j=c_j^p$ and $P_j^p/(j^4S_j)=c_j^p(j^4S_j)^{p/s-1}\le c_j^p$ since $p\le s$.
Let $E$ denote the event that the sample comes from one of the columns $\pm H_j$.
For every bounded function $h$, $\E[\xi h(|\xi|)\ind_E]=0$ since the two signs have equal probabilities.
Thus, by Jensen's inequality,
\begin{align}
 M(|\xi|)&=\E[\xi\ind_{E^c}\mid|\xi|],\notag\\
 \E[|M(|\xi|)|^s]
 &\le\E[|\xi|^s\ind_{E^c}]
 =2^{-s}q+\sum_{j\ge j_0}\frac{P_j^s}{j^4 S_j}
 \le 2^{-s}+\sum_{j\ge j_0}c_j^s\le1 .
 \label{eq:s-noise}
\end{align}
This is the reason for using both signs of $H_j$.

For the analysis of a given $j$, call a draw \emph{ordinary} if it is $\pm1/2$ or its index is less than $j$.
The conditional mean of an ordinary draw is $-2u_j$, where
\begin{equation}
  2u_j=
  \frac{\sum_{i\ge j}P_i/(i^4S_i)}
       {1-\sum_{i\ge j}(1/T_i+1/(i^4S_i))}.
  \label{eq:u}
\end{equation}
Indeed, the contribution of the excluded samples to the mean is exactly the numerator.
The numerator decreases and the denominator increases with $j$.
Furthermore, $P_i/(i^4S_i)=c_i(i^4S_i)^{-\beta}$ decreases by at least a factor of two at each step. Hence
\begin{equation}
 \frac{c_j}{2}(j^4S_j)^{-\beta}
 \le u_j\le 2c_j(j^4S_j)^{-\beta},\qquad
 u_j=T_j^{-\beta+o(1)} .
 \label{eq:u-size}
\end{equation}
This conditional distribution is only used in the analysis.
The actual samples always follow \eqref{eq:noise}.

\subsection{The objective function}
\label{app:objective}

We use all the indices $j\ge j_0$ in \eqref{eq:noise}, but only a subsequence of them for the function.
Starting with $j_0$, define the set $\mathcal J$ of selected indices recursively by
\begin{equation}
  j=T_i^2\qquad\text{if $j$ is the next selected index after $i$}.
  \label{eq:selected}
\end{equation}
In particular, if $i$ and $j$ are consecutive indices in $\mathcal J$, then $T_i=\sqrt j$.
We use the samples of indices between $i$ and $j$ to cross any earlier maxima that the iterate has missed.
Appendix~\ref{app:oldparts} gives the proof.

Set $f(0)=0$ and $x_1=0$. With $D_0$ from Lemma~\ref{lem:return}, let
\[
 d_0=D_0+6,\qquad h=\frac14,\qquad \theta=\frac{h}{4d_0}.
\]
For each $j\in\mathcal J$, let
\begin{equation}
 D_j=d_0\left\lfloor\frac{u_j\sqrt{T_j}}{d_0 j^2 R_j}\right\rfloor,\qquad v_j=K_j^{-4},\qquad
 b_j=\frac1{20}\sqrt{\frac{\theta u_jD_jH_j}{S_j}},\qquad
 L_j=\frac{10 b_j S_j}{H_j}.
 \label{eq:parts}
\end{equation}
Here $D_j$ and $L_j$ are the lengths indicated in Figure~\ref{fig:example}. The positive number $v_j$ determines the width of the short interval near the last maximum in the figure.
For the example with bounded derivative, we replace $b_j$ by $\min\{b_j,1/4\}$ in both the derivative and the definition of $L_j$.
In the rest of the proof, $b_j$ denotes the chosen value.

Let $\ell_{j_0}=-\theta h/(2(1+\theta))$ and take $f'(x)=-\theta u_{j_0}$ for $x\le \ell_{j_0}$.
For consecutive $j,j'$ in $\mathcal J$, let
\[
 B_j=\ell_j+D_j,\qquad a_j=B_j+2v_j-\theta u_j+b_j,\qquad
 \ell_{j'}=a_j+L_j+b_j-\theta u_{j'}.
\]
Divide $[\ell_j,B_j]$ into $D_j/d_0$ intervals of length $d_0$.
On each such interval with left endpoint $y$, define
\begin{equation}
  f'(y+w)=
  \begin{cases}
   -\theta u_j+\dfrac{2(1+\theta)u_j}{h}\min\{w,h-w\}, &0\le w\le h,\\
   -\theta u_j,&h\le w\le d_0 .
  \end{cases}
  \label{eq:rises}
\end{equation}
Note that $f'\le u_j$ on the entire interval, and $f'$ can be positive only in its first $h$ units.
The increase in the function value is
\begin{align}
 f(y+d_0)-f(y)
 &=-\theta u_j d_0+\frac{(1+\theta)u_jh}{2}
   =(1+2\theta)\theta u_j d_0\ge \theta u_j d_0.
 \label{eq:gain}
\end{align}
On $[B_j,\ell_{j'}]$, define
\begin{equation}
 f'(x)=
 \begin{cases}
 -\theta u_j+x-B_j, & B_j\le x\le B_j+v_j,\\
 -\theta u_j+2v_j-(x-B_j), & B_j+v_j\le x\le a_j,\\
 -b_j, & a_j\le x\le a_j+L_j,\\
 -b_j+x-(a_j+L_j), & a_j+L_j\le x\le \ell_{j'} .
 \end{cases}
 \label{eq:derivative}
\end{equation}
The last local maximum in this part is attained at $B_j+2v_j-\theta u_j$.

We next check the lengths of these intervals and the properties of $f$.
Using \eqref{eq:scales-o} and \eqref{eq:u-size}, we obtain
\begin{align}
 D_j &=T_j^{1/2-\beta+o(1)},&
 u_jD_j &=T_j^{1/2-2\beta+o(1)}\longrightarrow\infty,\notag\\
 b_j &=T_j^{\nu+o(1)},&
 L_j&=T_j^{\alpha+\nu+o(1)},
 \label{eq:lengths}
\end{align}
where $\nu=\gamma/2$ for the original choice and $\nu=\min\{\gamma/2,0\}$ for the bounded derivative.
Indeed, the argument of the floor in \eqref{eq:parts} tends to infinity, so rounding changes $D_j$ by a factor of at most two.
Before taking the minimum, $b_j^2$ has exponent $1/2-2\beta+(1-\alpha)-1=\gamma$.
In both cases,
\begin{equation}
  -\frac{\alpha}{2}<\nu<\frac14,\qquad
  u_j=o(b_j),\qquad u_j=o(v_j),\qquad
  2\max\{\nu,0\}+2\alpha<1 .
  \label{eq:slopes}
\end{equation}
For the first two inequalities, use $\gamma/2+\alpha/2=1/4-\beta>0$ and $\beta\ge\alpha$.
The last one follows from $\alpha<1/4$ and $\nu<1/4$.

Since $u_{j'}<u_j$, all the intervals above have positive length for large $j_0$.
The derivative is continuous and piecewise linear. Its slopes in \eqref{eq:rises} have magnitude at most $2(1+\theta)u_j/h\le1$ and those in \eqref{eq:derivative} belong to $\{-1,0,1\}$.
Thus $f$ is $1$-smooth.
By \eqref{eq:gain}, $f(B_j)-f(\ell_j)\ge\theta u_jD_j$.
After $B_j$, the total decrease up to $\ell_{j'}$ is bounded by
\begin{align*}
 \frac{(\theta u_j)^2}{2}+\frac{b_j^2}{2}+b_jL_j+\frac{b_j^2}{2}
 &\le \frac{(\theta u_j)^2}{2}+\frac{\theta u_jD_jH_j}{400S_j}+\frac{\theta u_jD_j}{40}
 \le\frac{\theta u_jD_j}{2}
\end{align*}
for large $j_0$, since $H_j/S_j\to0$ and $u_jD_j\to\infty$.
Thus $f(x)\ge f(\ell_j)+\theta u_jD_j/2$ on $[B_j,\ell_{j'}]$.
On each interval in \eqref{eq:rises}, the minimum occurs at $y+\theta h/(2(1+\theta))$ and the decrease from $f(y)$ to this minimum is at most $\theta u_j h$.
This is smaller than the increase in \eqref{eq:gain} and also smaller than $\theta u_jD_j/2$.
Since $u_j$ decreases with $j$, the first of these minima, at zero, is a global minimum.
It follows that $f(0)=\inf_x f(x)=0$ and $f(x)\to\infty$ as $|x|\to\infty$.
For the bounded choice, $|f'(x)|\le1/4$ by taking $j_0$ large.

We also record two bounds on the preceding parts of the function.
\begin{equation}
  1+|\ell_j|=T_j^{o(1)},\qquad |f'(x)|\le R_j\quad (x\le B_j).
  \label{eq:oldslopes}
\end{equation}
The first follows by summing the lengths of the preceding parts, each at most a constant times $T_{j-1}$ for large $j$.
For the second, note that $b_i\le H_i$ for all $i\in\mathcal J$ by \eqref{eq:scales-o} and \eqref{eq:lengths}.

\subsection{Two estimates for the samples}
\label{app:event-lemmas}

We need a bound for sums of random signs and a bound for the movement due to ordinary samples.

\begin{lemma}\label{lem:sign}
Let $\epsilon_1,\ldots,\epsilon_K$ be independent uniform random signs and $Y_k=\sum_{i=1}^k\epsilon_i/\sqrt i$.
For any $q>0$,
\[
 \Prob\left(\max_{1\le k\le K}Y_k<1\right)
 \le \frac{2}{q+2}+\frac{(q+2)^2}{\sum_{i=1}^K 1/i}.
\]
\end{lemma}

\begin{proof}
Stop the sum as soon as $Y_k\ge1$ or $Y_k\le-q$, and at $K$ if neither has occurred.
Denote the stopping time by $\tau$.
The event $\{\tau\ge i\}$ is determined before drawing $\epsilon_i$.
Hence
\begin{align*}
 \E[Y_\tau]&=\sum_{i=1}^K\frac{\E[\epsilon_i\ind_{\{\tau\ge i\}}]}{\sqrt i}=0,\\
 \E[Y_\tau^2]
 &=\sum_{i=1}^K\frac{\Prob(\tau\ge i)}{i}
   +2\sum_{1\le i<k\le K}
       \frac{\E[\epsilon_i\epsilon_k\ind_{\{\tau\ge k\}}]}{\sqrt{ik}}
 =\sum_{i=1}^K\frac{\Prob(\tau\ge i)}{i}.
\end{align*}
Each increment has magnitude at most one, so $-q-1\le Y_\tau\le2$.
Writing $P_-=\Prob(Y_\tau\le-q)$, we have $0=\E[Y_\tau]\le-qP_-+2(1-P_-)$, which implies $P_-\le 2/(q+2)$.
If $P_0$ is the probability that neither boundary is reached by time $K$, then
\[
 P_0\sum_{i=1}^K\frac1i\le \E[Y_\tau^2]\le(q+2)^2 .
\]
The probability in the lemma is at most $P_-+P_0$.
\end{proof}

We fix an index $j\ge j_0$ and omit the subscript $j$ when there is no ambiguity.
Write $\epsilon_k$ for the sign of $-\xi_t$ at the $k$-th occurrence of a value $\pm H$.
When describing the distribution of these signs, we can first determine which draws are from the two columns $\pm H$ and then draw their signs independently.
This gives the same distribution as \eqref{eq:noise}.
By Lemma~\ref{lem:sign} with $q=j^2$ and $\log K\ge j^6$,
\begin{equation}
  \Prob\left(\max_{k\le K}\sum_{i=1}^k\frac{\epsilon_i}{\sqrt i}<1\right)
     \le Cj^{-2}.
  \label{eq:signhit}
\end{equation}

\begin{lemma}\label{lem:ordinary}
With probability at least $1-2S^{-3}$, every interval $[m,n]\subseteq[1,S]$ consisting only of ordinary draws satisfies
\begin{align}
 \left|\sum_{t=m}^n\frac{\xi_t+2u}{A_t}\right|
 &\le\frac{C R\sqrt{(n-m+1)\log S}}{A_m},\label{eq:abelfirst}\\
 \sum_{t=m}^n\frac{\pm(\xi_t+2u)-u/2}{A_t}
 &\le\frac{C R^2\log S}{u A_m}
 \quad\text{for both signs}.
 \label{eq:abelsecond}
\end{align}
\end{lemma}

\begin{proof}
Fix deterministic $m,n$ and condition only on all samples in $[m,n]$ being ordinary.
These samples are independent, have mean $-2u$ by \eqref{eq:u}, and belong to $[-R,R]$.
Thus Hoeffding's inequality gives
\[
 \Prob\left(\left|\sum_{t=m}^n(\xi_t+2u)\right|>
       4R\sqrt{(n-m+1)\log S}\ \middle|\ [m,n]\text{ is ordinary}\right)\le 2S^{-8}.
\]
The probability that an interval is ordinary and violates this bound is no larger.
Taking a union bound over all intervals proves that, except on an event of probability at most $2S^{-3}$, the bound holds on every ordinary interval and hence on each of its prefixes.

For any numbers $h_t$, write $F_k=\sum_{t=m}^k h_t$. Summation by parts gives
\begin{equation}
 \sum_{t=m}^n\frac{h_t}{A_t}
 =\frac{F_n}{A_n}+\sum_{t=m}^{n-1}F_t
                         \left(\frac{1}{A_t}-\frac{1}{A_{t+1}}\right).
 \label{eq:abel}
\end{equation}
All the coefficients on the right hand side are nonnegative and sum to $1/A_m$.
Taking $h_t=\xi_t+2u$ gives \eqref{eq:abelfirst}.
For $h_t=\pm(\xi_t+2u)-u/2$, we have
\begin{align*}
 F_k &\le4R\sqrt{(k-m+1)\log S}-\frac{u(k-m+1)}2\\
     &=\frac{8R^2\log S}{u}
        -\frac{u}{2}\left(\sqrt{k-m+1}-\frac{4R\sqrt{\log S}}{u}\right)^2
      \le\frac{8R^2\log S}{u}.
\end{align*}
Substitution into \eqref{eq:abel} proves \eqref{eq:abelsecond}.
In particular, these inequalities hold with the actual denominator $A_t$ that uses $\xi_t$.
\end{proof}

\subsection{Events used for all parts of the function}
\label{app:events}

Let $\tau_k$ be the time of the $k$-th occurrence of $\pm H$. Define
\begin{equation}
 t_*=\lceil\sqrt T\rceil,\qquad t_0=\lfloor T/j^2\rfloor,\qquad
 d_*=\lfloor T^{1-\alpha/2}\rfloor .
 \label{eq:times}
\end{equation}
We start estimating the displacement at $t_*$, when $A_{t-1}$ is already large enough to control the fluctuation in \eqref{eq:abelsecond}.
For $j\in\mathcal J$, by $t_0$ we want to reach $B$ before observing $\pm H$.
After crossing the maximum, we need $d_*$ consecutive ordinary draws to go far enough into the decreasing interval.

For this $j$, we require the following events.
\begin{enumerate}
 \item $t_0\le\tau_1\le jT$, $\tau_K\le 2KT$, and there are at most $2K^2$ occurrences of $\pm H$ by time $S$.
 \item No draw of $P$ or of a higher index occurs by time $S$.
 Any two occurrences of $\pm H$ by that time are separated by at least $2d_*$ iterations.
 \item The maximum in \eqref{eq:signhit} is at least one, and the inequalities of Lemma~\ref{lem:ordinary} hold.
\end{enumerate}

We verify that the failure probabilities are summable in $j$.
Since the probability of $\pm H$ is $1/T$,
\[
 \Prob(\tau_1<t_0)\le \frac{t_0}{T}\le j^{-2},\qquad
 \Prob(\tau_1>jT)=(1-1/T)^{jT}\le\ee^{-j}.
\]
The expected counts up to $2KT$ and $S$ are $2K$ and $K^2$, respectively.
By the binomial Chernoff bounds, the other two failure probabilities in the first event are at most $\ee^{-K/4}$ and $\ee^{-K^2/3}$.
For the second event, a union bound gives
\begin{align}
 \Prob(\text{a draw of }P\text{ or a higher index by }S)
 &\le j^{-4}+S\sum_{i>j}\left(\frac{1}{T_i}+\frac{1}{i^4 S_i}\right)
 \le j^{-4}+\frac{4S}{T_{j+1}},\notag\\
 \Prob(\text{two occurrences less than }2d_*\text{ apart})
 &\le\frac{2Sd_*}{T^2}\le 2K^2 T^{-\alpha/2}.
 \label{eq:badpair}
\end{align}
Both bounds are summable by \eqref{eq:choose}. Indeed, $S=T^{1+o(1)}$, $T_{j+1}\ge T^{\ee^{j+1}}$ and $K^2T^{-\alpha/2}\le T^{-\alpha/4}$ for large $j$.
The third event fails with probability at most $Cj^{-2}+2S^{-3}$.

We also need sufficiently many indices for which the first occurrence of $\pm H_j$ is $-H_j$.
For different $j$, the signs of these first occurrences are independent uniform random signs.
Indeed, we can first generate all the column indices in \eqref{eq:noise} with the two columns $\pm H_j$ grouped together, and then generate the signs independently.
Each group of positive probability occurs eventually with probability one.
Hence a binomial Chernoff bound gives, for some $c>0$ and all large $j$,
\begin{equation}
 \Prob\left(\sum_{l=\lceil j/2\rceil}^{j-1}
   \ind_{\{\text{the first occurrence of $\pm H_l$ is $-H_l$}\}}<j/8\right)
 \le \ee^{-cj}.
 \label{eq:many-signs}
\end{equation}

By the Borel--Cantelli lemma, almost surely the three events above hold for every sufficiently large index and the count in \eqref{eq:many-signs} is at least $j/8$ for all large $j$.
By Lemma~\ref{lem:return} with $e=1$ and \eqref{eq:Aevent}, almost surely there is a finite $N$ such that \eqref{eq:return} holds on all the indicated intervals starting at or after $N$ and $A_{t-1}\ge c_0\sqrt t$ for every $t\ge N$.
In the rest of the construction we fix a realization with these properties.
We do not impose any restriction on the first $N-1$ samples.

\subsection{Crossing the earlier parts of the function}
\label{app:oldparts}

Consider consecutive indices $i,j$ in $\mathcal J$, with $j$ sufficiently large.
We show that
\begin{equation}
 x_t\ge a_i+1\qquad\text{for all } t\ge\lceil\sqrt{T_j}\rceil .
 \label{eq:previous}
\end{equation}
The point of this step is that we do not have to assume success at index $i$ or at any earlier index.

\paragraph{Points to be reached.}
List the endpoints of all the intervals of length $d_0$ in \eqref{eq:rises} up to and including the part of index $i$, in increasing order without repetitions.
Append $a_i+L_i$ to the list.
It starts at $\ell_{j_0}$ and ends with $B_i,a_i+L_i$.
Two consecutive points $y,y'$ in this list are either the endpoints of an interval in \eqref{eq:rises}, or $y=B_k$ and $y'$ is the start of the next part or the last point $a_i+L_i$.

We record three properties of this list.
\begin{enumerate}
\item
By \eqref{eq:lengths}, \eqref{eq:slopes} and \eqref{eq:oldslopes}, $a_i+L_i<T_i=\sqrt j$ for large $i$.
Consecutive points are at least one unit apart, so there are at most $2+\sqrt j$ points.
Also $|f'(x)|\le T_i$ for all $x\le a_i+L_i$.
\item
For every point $y$ in the list,
\begin{equation}
 T_i^{-1}\le -f'(x)\le T_i\qquad (y-D_0-2\le x\le y).
 \label{eq:oldpoint}
\end{equation}
Indeed, the last $d_0-h>D_0+2$ units in \eqref{eq:rises} have derivative $-\theta u_k$.
Before the start of a new part, the derivative increases from $-b_k$ to $-\theta u_{k'}$, where $k'$ is the next index in $\mathcal J$.
This increase is preceded by an interval of length $L_k>D_0+2$ with derivative $-b_k$.
Also $b_k\ge u_k\ge u_i$ for all the indices used here, and $\theta u_i=T_i^{-\beta+o(1)}\ge T_i^{-1}$.
For the first point, \eqref{eq:oldpoint} holds on the entire half line to its left.
\item
For consecutive points $y,y'$,
\begin{equation}
 T_i^{-1}\le -f'(x)\le T_i\qquad(y+h\le x\le y').
 \label{eq:oldpoint2}
\end{equation}
For \eqref{eq:rises} this follows from the constant derivative.
If $y=B_k$, the local maximum in \eqref{eq:derivative} is to the left of $y+h/2$ since $2v_k<h/2$.
From $y+h$ to $a_k+L_k$ the magnitude of the negative derivative is at least $\min\{h/2,b_k\}$.
On the remaining interval, if any, use the same bound as in \eqref{eq:oldpoint}.
\end{enumerate}

Let $N_j=\lceil j^{2/\alpha}\rceil$. For large $j$, $N_j\ge N$, and for $t\ge N_j$ we have
\[
 t^{-\alpha/2}\le j^{-1}\le T_i^{-1},\qquad
 t^{1/4}\ge j^{1/(2\alpha)}\ge T_i .
\]
We say that a point $y$ is reached if $x_t\ge y$ at some time $t\ge N_j$.
By \eqref{eq:oldpoint} and \eqref{eq:protected}, after reaching $y$, the iterate always stays above $y-D_0-1$.
Also $x_{N_j}\ge-N_j$ since the steps have length at most one.
Applying \eqref{eq:protected} at $-N_j$ yields $x_t\ge-N_j-D_0-1$ for $t\ge N_j$.

\paragraph{Progress from one point to the next.}
By \eqref{eq:many-signs}, at least $j/8$ indices $l$ between $\lceil j/2\rceil$ and $j-1$ have $-H_l$ as the first occurrence of $\pm H_l$.
For each such $l$, consider the iterations from $\lceil\sqrt{T_l}\rceil$ to $S_l$.
By \eqref{eq:choose}, these intervals are disjoint, start after $N_j$ and end before $\lceil\sqrt{T_j}\rceil-1$.
We will show that each interval allows us to reach at least one more point unless all of them have already been reached.

Suppose $y$ has been reached by the start of this interval and $y'$ is the next point.
For the first interval we can start with $y=\ell_{j_0}$ even if this point has not yet been reached, using the bound $x_t\ge-N_j-D_0-1$.
Let $\tau$ be the time of the first occurrence of $\pm H_l$ and $d_*=\lfloor T_l^{1-\alpha/2}\rfloor$.
By Appendix~\ref{app:events},
\[
 \lfloor T_l/l^2\rfloor\le\tau\le lT_l,\qquad
 \xi_\tau=-H_l,\qquad \tau+d_*<S_l .
\]
All draws before $\tau$ and the next $d_*$ draws after $\tau$ are ordinary for index $l$.
Suppose, to the contrary, that $y'$ is not reached by time $\tau+d_*+1$.

For $N_j\le t\le \tau+d_*$, $x_t<y'$ gives $|f'(x_t)|\le T_i$.
Before $N_j$, we have $|f'(x_t)|\le |x_t|\le N_j$ by smoothness and $f'(0)=0$.
Since $j\le2l$, $N_j+T_i+R_l=T_l^{o(1)}$ uniformly over these $l$.
It follows that
\begin{align}
 A_{\tau-1}&\le A_0+(N_j+T_i+R_l)\sqrt{l T_l}\le T_l^{1/2+o(1)}=o(H_l),\notag\\
 \frac{A_{\tau+d_*}^2}{H_l^2}
 &\le\frac{A_{\tau-1}^2+(H_l+T_i)^2+d_*(T_i+R_l)^2}{H_l^2}=1+o(1).
 \label{eq:oldA}
\end{align}
Here $H_l=T_l^{1-\alpha+o(1)}$ and $\alpha<1/4$.

On any interval $[m,n]$ of ordinary draws within these iterations with $m\ge\lceil\sqrt{T_l}\rceil$ and $-f'(x_t)\ge T_i^{-1}$ throughout, \eqref{eq:abelsecond} gives
\begin{align}
 x_{n+1}-x_m
 &=\sum_{t=m}^n\frac{2u_l-f'(x_t)}{A_t}
     -\sum_{t=m}^n\frac{\xi_t+2u_l}{A_t}\notag\\
 &\ge \sum_{t=m}^n\frac{3u_l/2+T_i^{-1}}{A_t}
     -\sum_{t=m}^n\frac{\xi_t+2u_l-u_l/2}{A_t}\notag\\
 &\ge T_i^{-1}\sum_{t=m}^n\frac1{A_t}
       -\frac{C R_l^2\log S_l}{u_l c_0 T_l^{1/4}}
 \ge T_i^{-1}\sum_{t=m}^n\frac1{A_t}-o(1),
 \label{eq:oldmove}
\end{align}
since the error is $T_l^{\beta-1/4+o(1)}$.

We first show that $x_\tau\ge y-o(1)$.
If $x_t<y$ from $\lceil\sqrt{T_l}\rceil$ to $\tau$, then \eqref{eq:oldpoint} and the bound after reaching $y$ allow us to apply \eqref{eq:oldmove}.
For the first point, \eqref{eq:oldpoint} holds for every $x\le y$.
By \eqref{eq:oldA}, the resulting displacement is at least
\[
 \frac{\lfloor T_l/l^2\rfloor-\lceil\sqrt{T_l}\rceil}{T_i A_{\tau-1}}-o(1)
 \ge T_l^{1/2-o(1)}>N_j+D_0+2 ,
\]
which is impossible.
Otherwise, if $x_\tau<y$, consider the last step starting at or above $y$ before $\tau$.
Its length is at most $(T_i+R_l)/(c_0 T_l^{1/4})=o(1)$.
Applying \eqref{eq:oldmove} to the subsequent steps up to $\tau-1$ proves the claim.

By \eqref{eq:oldA}, the displacement at $\tau$ is
\[
 x_{\tau+1}-x_\tau
 =\frac{H_l-f'(x_\tau)}
        {\sqrt{A_{\tau-1}^2+(H_l-f'(x_\tau))^2}}
 =1-o(1).
\]
Thus $x_{\tau+1}\ge y+2h$. By \eqref{eq:oldpoint2} and \eqref{eq:oldmove}, the iterate cannot return to $y+h$ in the next $d_*$ steps, since the displacement up to a first return is at least $-o(1)$.
Applying \eqref{eq:oldmove} to all these steps gives
\[
 x_{\tau+d_*+1}-x_{\tau+1}
 \ge \frac{d_*}{2T_iH_l}-o(1)
 =T_l^{\alpha/2+o(1)}>y'-y ,
\]
a contradiction. This proves that $y'$ is reached within the indicated time.

Since $j/8>2+\sqrt j$ for large $j$, the last point $a_i+L_i$ is reached before $\lceil\sqrt{T_j}\rceil$.
Using $L_i>D_0+2$ and \eqref{eq:protected} at that point proves \eqref{eq:previous}.

\subsection{Movement before the first large observation}
\label{app:before}

We now fix a sufficiently large $j\in\mathcal J$ and again omit the subscript $j$.
By \eqref{eq:previous}, \eqref{eq:rises} and \eqref{eq:derivative}, for $t\ge t_*$,
\begin{equation}
  x_t\le B\quad\Longrightarrow\quad f'(x_t)\le u.
  \label{eq:leftder}
\end{equation}
Indeed, the iterate cannot return to the increasing intervals of the preceding part.
From the preceding decreasing interval to $\ell$, the derivative stays negative. On $[\ell,B]$ it is at most $u$.

\paragraph{Reaching the right endpoint of the increasing interval.}
Before the first occurrence of $\pm H$, all samples are ordinary.
Until the first time $x_t\ge B$, \eqref{eq:oldslopes} gives $|g_t|\le2R$.
Using $|x_{t+1}-x_t|\le1$ for $t<N$ and $A_{t-1}\ge c_0\sqrt t$ for $t\ge N$, we get, up to this first crossing and time $t_*$,
\begin{equation}
 |x_t|\le N+\frac{2R}{c_0}\sum_{i=N}^{t_*-1}\frac1{\sqrt i}
 \le N+C R\sqrt{t_*}=T^{1/4+o(1)}=o(D).
 \label{eq:early}
\end{equation}
Since $B=\ell+D\ge D$ for large $j$, this also excludes a crossing by $t_*$.

On any ordinary interval $[m,n]$, the exact displacement is
\begin{equation}
 x_{n+1}-x_m
  =\sum_{t=m}^n\frac{2u-f'(x_t)}{A_t}
    -\sum_{t=m}^n\frac{\xi_t+2u}{A_t}.
 \label{eq:ordstep}
\end{equation}
For $m\ge t_*$, the right hand side of \eqref{eq:abelsecond} is bounded by
\begin{equation}
 \frac{C R^2\log S}{u c_0 T^{1/4}}
   =T^{\beta-1/4+o(1)}=o(v).
 \label{eq:small-dr}
\end{equation}
Suppose $x_t<B$ for all $t_*\le t\le t_0$.
Then $A_t\le A_0+2R\sqrt t\le3R\sqrt t$ for $t_*\le t<t_0$.
Using \eqref{eq:leftder}, \eqref{eq:ordstep} and \eqref{eq:abelsecond}, we have
\begin{align*}
 x_{t_0}-x_{t_*}
 &\ge \frac{u}{2}\sum_{t=t_*}^{t_0-1}\frac1{A_t}
      -\sum_{t=t_*}^{t_0-1}\frac{\xi_t+2u-u/2}{A_t}\\
 &\ge \frac{u}{6R}\sum_{t=t_*}^{t_0-1}\frac1{\sqrt t}-o(v)
 \ge \frac{u\sqrt T}{12jR}-o(v).
\end{align*}
Here $\sum_{t=t_*}^{t_0-1}1/\sqrt{t}\ge(t_0-t_*)/\sqrt{t_0}\ge\sqrt{T}/(2j)$ for large $j$.
The last lower bound on the displacement divided by $D\le u\sqrt T/(j^2R)$ tends to infinity.
This contradicts $x_{t_0}<B$, since $\ell=o(D)$ and \eqref{eq:early} holds.
Thus the first $t$ with $x_t\ge B$ lies in $(t_*,t_0]$.

\paragraph{Staying close to the maximum.}
We next prove that
\begin{equation}
  B-v/2\le x_{\tau_1}\le B+v/2 .
  \label{eq:wait}
\end{equation}
Up to the first exit from $[B-v/2,B+v/2]$ following the crossing of $B$, every ordinary step after $t_*$ has length at most $C R T^{-1/4}=o(v)$.
This bound also applies to the step that first crosses $B$.
By \eqref{eq:rises}, \eqref{eq:derivative} and $u=o(v)$,
\begin{align*}
 2u-f'(x)&\ge u &&\text{if } B-v/2\le x\le B-v/4,\\
 2u-f'(x)&\le (2+\theta)u-v/4\le-u &&\text{if } B+v/4\le x\le B+v/2 .
\end{align*}
For an exit on the right, consider the last step starting at or below $B+v/4$ before the exit.
That step ends at most $o(v)$ above $B+v/4$.
Until the exit, all remaining steps start in the right interval above.
By \eqref{eq:ordstep}, \eqref{eq:abelsecond} with the minus sign and \eqref{eq:small-dr}, their total displacement is at most $o(v)$.
It cannot reach $v/4-o(v)$.
For an exit on the left, the same calculation starting from the last step at or above $B-v/4$ uses the plus sign in \eqref{eq:abelsecond} and gives a total displacement at least $-o(v)$.
Neither exit is possible before the update at $\tau_1$, proving \eqref{eq:wait}.

\subsection{Crossing the local maximum}
\label{app:cross}

From time $\tau_1$ on, we first make all estimates up to and including the step that would leave $[\ell,a+L]$, or up to $S$ if there is no exit.
We then show there is no such exit.
Let $F=R+1+b$.
While $x_t$ is in this interval, an ordinary observation gives $|g_t|\le C F$, and at time $\tau_k$ we have $|g_{\tau_k}+\epsilon_k H|\le C F$.
All the stochastic gradients before $\tau_1$ also have magnitude at most $C F$ by the previous subsection.
Each of the first $k$ large observations contributes $H^2+\cO(HF+F^2)$ to $A_{\tau_k}^2$, while each ordinary observation contributes at most $C F^2$.
Consequently,
\begin{align}
 A_{\tau_k}^2
 &= kH^2+\cO\left(kHF+S F^2+A_0^2\right),\notag\\
 x_{\tau_k+1}-x_{\tau_k}
 &=\frac{\epsilon_k H+\cO(F)}
         {\sqrt{kH^2+\cO(kHF+S F^2+A_0^2)}}\notag\\
 &=\frac{\epsilon_k}{\sqrt k}
       +\cO\left(\frac{F}{H}+\frac{S F^2}{H^2}\right).
 \label{eq:kick}
\end{align}
For the last equality we divide by $H\sqrt k$ and use $|(1+x)^{-1/2}-1|\le2|x|$ for $|x|\le1/2$.
The relative error tends to zero since
\[
 \frac{F}{H}=T^{\max\{\nu,0\}-1+\alpha+o(1)},\qquad
 \frac{S F^2}{H^2}=T^{2\max\{\nu,0\}+2\alpha-1+o(1)} .
\]
Both exponents are negative by \eqref{eq:slopes}.
Even after multiplying by $2K^2$, the sum of the absolute errors in \eqref{eq:kick} is $o(v)$.
For $A_t^2$, with $1\le k\le 2K^2$ equal to the number of occurrences up to $t$, the same estimate gives
\begin{equation}
       H/2\le A_t\le C K H \qquad (\tau_1\le t\le S).
       \label{eq:after-denom}
\end{equation}

For any ordinary interval after $\tau_1$, by \eqref{eq:abelfirst},
\begin{equation}
 \left|\sum_{t=m}^n\frac{\xi_t+2u}{A_t}\right|
 \le \frac{C R\sqrt{S\log S}}{H}=T^{\alpha-1/2+o(1)} .
 \label{eq:post-error}
\end{equation}
There are at most $2K^2+1$ such intervals between the large observations.
The bound in \eqref{eq:post-error} multiplied by this number is still $o(v)$.
The same is true for the maximum ordinary step length $CF/H$.

\paragraph{The iterate stays in the current part.}
For an ordinary interval $[m,n]$ after $\tau_1$, we claim that
\begin{equation}
 x_{n+1}\ge\min\{x_m,B\}
            -\frac{C F}{H}-\frac{C R\sqrt{S\log S}}{H}.
 \label{eq:lastcross}
\end{equation}
If $x_{n+1}\ge B$, the inequality follows immediately.
If all the iterates in the interval are below $B$, the first sum in \eqref{eq:ordstep} is nonnegative, and \eqref{eq:post-error} gives the claim.
Otherwise, consider the last step starting at or above $B$.
Its endpoint is at least $B-CF/H$, and the first sum in \eqref{eq:ordstep} over the remaining steps is nonnegative.
This proves \eqref{eq:lastcross}, including for every prefix of an ordinary interval.

Each occurrence of $\pm H$ can move the iterate by at most one.
Starting from \eqref{eq:wait} and applying \eqref{eq:lastcross} successively, every position after the first large observation is at least
\[
 B-v/2-2K^2-o(v)>\ell,
\]
since $2K^2=o(D)$.
For the other direction, $f'(x)\ge-b$ on $[\ell,a+L]$.
Summing \eqref{eq:ordstep} on the ordinary intervals and using \eqref{eq:after-denom}, we obtain, for every prefix,
\begin{equation}
 x_{t+1}-B
 \le v/2+2K^2+\frac{2(2u+b)S}{H}+o(v)<\frac L2.
 \label{eq:rightbound}
\end{equation}
Here $L=10bS/H$, $u=o(b)$ and $K^2=o(L)$ by \eqref{eq:lengths} and \eqref{eq:slopes}.
These two bounds exclude a first exit, so the estimates hold up to time $S$.

\paragraph{One of the first $K$ large observations crosses the maximum.}
Suppose $x_{\tau_k+1}<B+3v$ for all $1\le k\le K$.
Then each ordinary interval between consecutive large observations loses at most $3v$ plus the two error terms in \eqref{eq:lastcross}.
For $1\le k\le K$, summing \eqref{eq:kick} and \eqref{eq:lastcross} gives
\[
 x_{\tau_k+1}\ge B-\frac v2+\sum_{i=1}^k\frac{\epsilon_i}{\sqrt i}
                      -3Kv-o(v).
\]
Since the maximum of the partial sums is at least one on our event and $Kv=K^{-3}\to0$, this contradicts the supposition.
Hence for some $k\le K$,
\begin{equation}
  x_{\tau_k+1}\ge B+3v,\qquad \tau_k\le 2KT .
  \label{eq:cross}
\end{equation}

\subsection{Time spent on the decreasing interval}
\label{app:stay}

Consider the first $k$ satisfying \eqref{eq:cross}.
The next $d_*$ observations are ordinary by the separation of the large observations and $2KT+d_*<S$.
Let
\[
    y_i=x_{\tau_k+1+i}-(B+2v-\theta u),\qquad 0\le i\le d_* .
\]
The origin of this coordinate is the local maximum of $f$.
By \eqref{eq:cross}, $y_0\ge v+\theta u$.
While $y_i\ge0$, we have $f'(x_{\tau_k+1+i})=-\min\{y_i,b\}$ by \eqref{eq:derivative} and \eqref{eq:rightbound}.
Thus, for each prefix of these steps, \eqref{eq:ordstep}, \eqref{eq:after-denom} and \eqref{eq:post-error} give
\begin{align}
 y_n
 &\ge v+\theta u+\sum_{i=0}^{n-1}\frac{2u+\min\{y_i,b\}}{A_{\tau_k+1+i}}-o(v)\notag\\
 &\ge \frac v2+\frac{1}{C K H}\sum_{i=0}^{n-1}\min\{y_i,b\}.
 \label{eq:grow}
\end{align}
In particular, the right hand side is positive. Induction excludes a first negative $y_n$.

When $b$ grows with $T$, we need to account for the length of the interval on which $f'$ decreases from zero to $-b$.
Let $z_0=v/2$ and $z_{i+1}=z_i+\min\{z_i,b\}/(C K H)$.
It follows from \eqref{eq:grow} by induction that $y_i\ge z_i$.
As long as $z_i<b$, we have $z_{i+1}=(1+1/(CKH))z_i$.
Thus the first index $n_0$ with $z_{n_0}\ge b$ satisfies
\[
 n_0\le 1+\frac{\max\{0,\log(2b/v)\}}{\log(1+1/(CKH))}
 \le C'KH\log(2+b/v)=T^{1-\alpha+o(1)}=o(d_*).
\]
For $i\ge n_0$, $z_i$ increases by $b/(CKH)$ in every step.
Recalling $a=B+2v-\theta u+b$, we obtain
\begin{align}
 x_{\tau_k+1+d_*}-a
 &=y_{d_*}-b
 \ge\frac{b(d_*-n_0)}{C K H}
 \ge\frac{b d_*}{2 C K H}
 =T^{\nu+\alpha/2+o(1)}.
 \label{eq:depth}
\end{align}
The last exponent is positive by \eqref{eq:slopes}. Hence the lower bound in \eqref{eq:depth} exceeds $4K^2+D_0+5$ for large $j$.
From then until time $S$, the remaining large observations can move the iterate to the left by at most $2K^2$ in total.
As long as $x_t\in[a,a+L]$, the first sum in \eqref{eq:ordstep} is positive and the accumulated errors over all ordinary intervals are at most $o(v)$.
Together with \eqref{eq:rightbound}, these bounds exclude an exit from $[a,a+L]$.

Consequently, almost surely for all sufficiently large $j\in\mathcal J$, the derivative equals $-b_j$ from time $2K_jT_j+d_*+1$ to $S_j$.
Here $d_*=\lfloor T_j^{1-\alpha/2}\rfloor$.
Since $(2K_jT_j+d_*)/S_j\to0$, averaging and applying Fatou's lemma give
\begin{equation}
 \liminf_{\substack{j\to\infty\\j\in\mathcal J}}\frac{G_{S_j}}{b_j^2}\ge1
 \quad\text{almost surely},\qquad
 \liminf_{\substack{j\to\infty\\j\in\mathcal J}}\frac{\E[G_{S_j}]}{b_j^2}
 \ge \E\left[\liminf_{\substack{j\to\infty\\j\in\mathcal J}}\frac{G_{S_j}}{b_j^2}\right]\ge1 .
 \label{eq:big}
\end{equation}

\subsection{The two subsequences and the critical case}
\label{app:consequences}

In this subsection, we take limits along $j\in\mathcal J$.
First let $n_j=\lfloor T_j^{1/8}\rfloor$.
Every step has length at most one, so $x_t\le n_j<B_j$ for $t\le n_j$ by \eqref{eq:lengths}.
It follows from \eqref{eq:oldslopes} that $|f'(x_t)|\le R_j$ for these $t$, whether or not a large observation occurs.
The probability of any nonordinary draw by $n_j$ is at most $C n_j/T_j$.
On the complementary event, $A_{n_j}\le A_0+2R_j\sqrt{n_j}$. Recalling $w_t=|f'(x_t)|^2/(A_{t-1}+|f'(x_t)|)$, we have
\[
 n_jG_{n_j}=\sum_{t=1}^{n_j}(A_{t-1}+|f'(x_t)|)w_t\le C R_j\sqrt{n_j} W_{n_j}.
\]
Thus, by Lemma~\ref{lem:weight},
\begin{align}
 \E[G_{n_j}]
 &\le \frac{C R_j}{\sqrt{n_j}}\E[W_{n_j}]+\frac{C R_j^2 n_j}{T_j}
 \le C R_j n_j^{-2\beta}+\frac{C R_j^2n_j}{T_j}
 \le T_j^{-\beta/4+o(1)} .
 \label{eq:small-subseq}
\end{align}
In the second inequality, we used $H_s(n_j)=n_j^{1/2-2\beta}$.
The last bound follows from $R_j=T_j^{o(1)}$ and $n_j=T_j^{1/8+o(1)}$.
It is summable by \eqref{eq:choose}. Therefore $G_{n_j}\to0$ almost surely and in expectation.

\paragraph{Failure of convergence.}
For $\gamma>0$, the bounded choice in \eqref{eq:parts} gives $b_j=1/4$ for all large $j$.
Since $|f'(x)|\le1/4$, \eqref{eq:big} gives $G_{S_j}\to1/16$ almost surely and in expectation.
Combining this with \eqref{eq:small-subseq} proves \eqref{eq:osc-exp} and \eqref{eq:osc-path}.
Without the restriction on $f'$, $b_j^2=T_j^{\gamma+o(1)}\to\infty$.
The same argument then gives a zero lower limit and an infinite upper limit.

\paragraph{Arbitrarily slow convergence.}
Suppose $\gamma=0$ and let $r_T>0$ be any prescribed sequence tending to zero.
Before taking the minimum with $1/4$, using $D_j\ge u_j\sqrt{T_j}/(2j^2R_j)$ and \eqref{eq:u-size} in \eqref{eq:parts}, we have
\begin{align}
 b_j^2
 &\ge\frac{\theta u_j^2\sqrt{T_j}H_j}{800j^2R_j S_j}\notag\\
 &\ge \frac{\theta c_j^3}{3200 j^2 R_j K_j^2(j^4K_j^2)^{2\beta}}
       T_j^{1/2-2\beta-\alpha}
 =\frac{\theta c_j^3}{3200 j^2 R_j K_j^2(j^4K_j^2)^{2\beta}} .
 \label{eq:slow-lower}
\end{align}
The upper estimate in \eqref{eq:u-size} gives at most $32$ times the last expression, so $b_j\to0$.
The right hand side of \eqref{eq:slow-lower} is positive and depends only on $j$ and $T_1,\ldots,T_{j-1}$.
Call it $q_j$.
For every integer $j$, whether selected or not, after choosing the preceding integers we can take $T_j$ large enough to satisfy \eqref{eq:choose} and $r_{K_j^2T_j}\le q_j/j$.
This defines the entire function and distribution before the run.
By \eqref{eq:big},
\[
 \frac{\E[G_{S_j}]}{r_{S_j}}\ge j\,\frac{\E[G_{S_j}]}{b_j^2}\longrightarrow\infty,\qquad
 \frac{G_{S_j}}{r_{S_j}}\ge j\,\frac{G_{S_j}}{b_j^2}\longrightarrow\infty\quad\text{almost surely}.
\]
This proves \eqref{eq:slow} and completes the proof of Theorem~\ref{thm:main}.

\paragraph{Powers of the iteration number.}
Since $\log S_j/\log T_j\to1$, \eqref{eq:lengths} and \eqref{eq:big} imply
\[
 \limsup_{T\to\infty}\frac{\log\E[G_T]}{\log T}\ge 2\nu,\qquad
 \limsup_{T\to\infty}\frac{\log G_T}{\log T}\ge 2\nu
 \quad\text{almost surely}.
\]
Here $2\nu=\gamma$ for the original choice and $2\nu=\min\{\gamma,0\}$ for the bounded choice.
Together with Appendix~\ref{app:upperconclusion}, this proves Theorem~\ref{thm:power} for $s<4/3$.

The same construction also gives the claimed power for the average gradient norm.
Indeed, for all sufficiently large $j\in\mathcal J$, almost surely,
\[
 \frac{1}{S_j}\sum_{t=1}^{S_j}|f'(x_t)|
 \ge\left(1-\frac{2K_jT_j+\lfloor T_j^{1-\alpha/2}\rfloor}{S_j}\right)b_j.
\]
The factor in parentheses tends to one.
Applying Fatou's lemma after dividing by $b_j$ gives the same lower limit of at least one in expectation.
Hence the power is at least $\nu$. The reverse bound follows from the Cauchy--Schwarz inequality in Section~\ref{sec:results} and Theorem~\ref{thm:power}.

\section{A Convex Example with Symmetric Noise}
\label{app:convex}

We now finish the proof of Theorem~\ref{thm:power} for $s\ge4/3$.
In this case $\gamma=1/p-1$.
We construct a fixed convex function and symmetric noise for which the power is attained almost surely.

Let $\eta=1$, $x_1=0$ and
\begin{equation}
 f(x)=
 \begin{cases}
 1/\log(\ee+x), &x\ge0,\\
 1-x/\ee, &x<0 .
 \end{cases}
 \label{eq:convex}
\end{equation}
The left and right derivatives at zero both equal $-1/\ee$. For $x>0$,
\begin{align*}
 f'(x)&=-\frac1{(\ee+x)\log^2(\ee+x)},\\
 f''(x)&=\frac{1}{(\ee+x)^2\log^2(\ee+x)}
           +\frac{2}{(\ee+x)^2\log^3(\ee+x)}
 \in[0,3/\ee^2].
\end{align*}
Thus $f$ is convex and $1$-smooth, $|f'(x)|\le1$ and $f(x_1)-f_*=1$.
Moreover, $x|f'(x)|\le1$ for $x\ge0$.

When $p<2$, take $\xi$ to be the product of an independent uniform random sign and a nonnegative variable $X$ satisfying
\[
   \Prob(X>x)=\frac{c}{x^p\log^2(\ee x)}\quad(x\ge1),\qquad
   \Prob(X=0)=1-c,
\]
where $0<c\le 1/(1+p)$.
Integrating the tail gives
\[
 \E[X^p]=c+cp\int_1^\infty\frac{dx}{x\log^2(\ee x)}=c(1+p)\le1.
\]
When $p=2$, let $\xi$ take values $\pm1/2$ with equal probabilities.
In both cases $M(X)=0$, so the second moment condition in Assumption~\ref{ass:moment} holds for every $s$.

We first show that
\begin{equation}
 \E[A_{t-1}^{-1}]\le C t^{-1/p}\log^{2/p}(\ee t) .
 \label{eq:convexden}
\end{equation}
For $p=2$ this follows from Lemma~\ref{lem:A}.
For $p<2$, let $b=t^{1/p}/\log^{2/p}(\ee t)$.
For large $t$ and $\max\{1,A_0\}\le v\le b$,
\[
 t V(v)\ge t\Prob(X>v)=\frac{ct}{v^p\log^2(\ee v)}\ge c(b/v)^p.
\]
For $A_0\le v<1$, the same inequality holds with a smaller constant since $V(v)\ge V(1)>0$ and $v\ge A_0$.
By \eqref{eq:laplace}, for $y\ge1$,
\[
 \Prob(b/A_{t-1}>y)\le\exp(1-c'y^p),
\]
where the probability is zero when $b/y<A_0$.
It follows that
\[
 b\,\E[A_{t-1}^{-1}]=\int_0^\infty\Prob(b/A_{t-1}>y)\,dy
       \le 1+\int_1^\infty\exp(1-c'y^p)\,dy\le C ,
\]
which proves \eqref{eq:convexden}.

Write $d_t=x_{t+1}-x_t$ and $a=A_{t-1}$.
Since the noise is symmetric, $\E_t[Q_a(\xi_t)]=0$.
Using $f'\le0$ and the monotonicity and $1/a$ Lipschitz continuity of $Q_a$, we obtain
\begin{align*}
 0\le\E_t[d_t]
 &=\E_t[Q_a(\xi_t)-Q_a(f'(x_t)+\xi_t)]\le |f'(x_t)|/a,\\
 \E_t[d_t^2]&\le\E_t[|g_t|^p]/a^p\le C/a .
\end{align*}
If $x_t<0$, then $x_t\E_t[d_t]\le0$. Otherwise $x_t|f'(x_t)|\le1$. Hence
\begin{equation}
 \E_t[x_{t+1}^2-x_t^2]=2x_t\E_t[d_t]+\E_t[d_t^2]\le C/A_{t-1}.
 \label{eq:x2}
\end{equation}

Let $B=T^{(1-1/p)/2}\log^{1+1/p}(\ee T)$ and $\tau=\min\{t\ge1:|x_t|>B\}$, with $\tau=\infty$ if the set is empty.
Since $\{\tau>t\}$ is known before drawing $\xi_t$, \eqref{eq:x2} and \eqref{eq:convexden} imply
\begin{align*}
 B^2\Prob(\tau\le T)
 &\le\E[x_{\min\{\tau,T\}}^2]
 =\sum_{t=1}^{T-1}\E\big[\ind_{\{\tau>t\}}\E_t[x_{t+1}^2-x_t^2]\big]\\
 &\le C\sum_{t=1}^{T-1}\E[A_{t-1}^{-1}]
 \le C T^{1-1/p}\log^{2/p}(\ee T).
\end{align*}
Consequently, $\Prob(\tau\le T)\le C/\log^2(\ee T)$.
On the event $\{\tau>T\}$, for all $t\le T$,
\[
 |f'(x_t)|\ge\frac1{(\ee+B)\log^2(\ee+B)}
 \ge\frac{c T^{(1/p-1)/2}}{\log^{3+1/p}(\ee T)} .
\]
Squaring, averaging and taking expectation yield
\[
 \E[G_T]\ge\Prob(\tau>T)\frac{c^2T^{1/p-1}}{\log^{6+2/p}(\ee T)}
          \ge \frac{c^2T^{1/p-1}}{2\log^{6+2/p}(\ee T)}
\]
for all sufficiently large $T$. Dividing the logarithm of this bound by $\log T$ and taking the lower limit gives $1/p-1$.
Since $\sum_{k\ge1}1/\log^2(\ee 2^k)<\infty$, the same lower bound for $G_T$ holds almost surely for all sufficiently large $T=2^k$.
This proves the two equalities in Theorem~\ref{thm:power} for $s\ge4/3$.
For the average gradient norm, averaging the lower bound on $|f'(x_t)|$ without squaring gives the power $(1/p-1)/2=\gamma/2$ by the same argument.

\section{Proof of Theorem~\ref{thm:tail}}
\label{app:tails}

We fix a distribution satisfying Assumptions~\ref{ass:iid} and~\ref{ass:tail} throughout this section.
Write $\lambda=1-1/r>0$.
Constants can depend on the distribution and the fixed parameters, but will be uniform over the functions in each bound.
We first prove the upper bound and \eqref{eq:tail-small}. For the lower bound we show how a large observation moves the iterate across one of the short increasing intervals in Figure~\ref{fig:tail}. We then give the function and estimate the number of iterations spent on the long decreasing intervals.

\subsection{Upper bound}
\label{app:tails-upper}

For any $k>r$ and $a\ge A_0$, integrating the upper bound in \eqref{eq:tail} gives
\begin{align}
 \E[X^k\ind_{\{X\le a\}}]
 &\le k\int_0^a x^{k-1}\Prob(X>x)\,dx
 \le C_k a^{k-r},\notag\\
 \E[X\ind_{\{X>a\}}]
 &=a\Prob(X>a)+\int_a^\infty\Prob(X>x)\,dx
 \le C a^{1-r}.
 \label{eq:tailtrunc}
\end{align}
The constants can be increased to cover $A_0\le a<x_0$.
For $a\ge x_0$, the lower bound in \eqref{eq:tail} gives $V(a)\ge\Prob(X>a)\ge c_1a^{-r}$.
Since $V(a)\ge V(x_0)>0$ for $a<x_0$, by \eqref{eq:tailtrunc},
\begin{align}
 c a^{-r}\le V(a)
 &=a^{-2}\E[X^2\ind_{\{X\le a\}}]+\Prob(X>a)\le C a^{-r},\notag\\
 u(a)
 &\le\E[X\min\{1,X^2/a^2\}]\le C a^{1-r}.
 \label{eq:uvtail}
\end{align}
Combining this result with Lemma~\ref{lem:A}, we obtain for all $q>0$,
\begin{equation}
  \E_i^z[A_{t-1}^{-q}]\le C_q\E_i^z[V(A_{t-1})^{q/r}]
               \le C'_q t^{-q/r}.
  \label{eq:rtailnegative}
\end{equation}
In the notation of \eqref{eq:Hreq}, we have
\[
 \sum_{t=1}^T \big(\E_i^z[B_t^2]\big)^{1/2}
 \le C\sum_{t=1}^T\left(\E_i^z[A_{t-1}^{2-4r}]\right)^{1/2}
 \le C'\sum_{t=1}^T t^{1/r-2}\le C'' .
\]
As $\E[X^p]<\infty$ for $1<p<r$, \eqref{eq:Wfinal} applies with $H(T)=\log(\ee T)$.
Taking $b=T^{1/r}$ in the truncation argument of Appendix~\ref{app:unweight} and using \eqref{eq:tailtrunc} gives
\begin{align}
 \E[U_T]&\le\sqrt{T\E[X^2\ind_{\{X\le b\}}]}+T\E[X\ind_{\{X>b\}}]
       \le C\big(\sqrt{Tb^{2-r}}+Tb^{1-r}\big)\le C' T^{1/r},
 \label{eq:EUtail}\\
 \E[U_T W_T]&\le C\log(\ee T)\left(\sqrt{T\E[X^2\ind_{\{X\le b\}}]}+
                         T\E[X\ind_{\{X>b\}}]\right)
 \le C' T^{1/r}\log(\ee T).
 \label{eq:EUWtail}
\end{align}
Substituting the latter inequality and $\E[W_T^2]\le C\log^2(\ee T)$ into \eqref{eq:Gdet}, we have
\[
 \E[G_T]\le C\left(T^{1/r-1}\log(\ee T)+\frac{\log^2(\ee T)}{T}\right)
 \le C'T^{-\lambda}\log(\ee T).
\]
This upper bound holds uniformly for the given $L$ and $\Delta_f$.
It is summable over $T=2^k$, so $G_T\to0$ almost surely for each fixed objective by the argument in Appendix~\ref{app:unweight}.

\subsection{A faster rate along a subsequence}
\label{app:subseq}

We prove \eqref{eq:tail-small} before giving the lower bound.
The key observation is that the increments $W_{2^k}-W_{2^{k-1}}$ sum to at most $W_{2^n}$ for $1\le k\le n$, and $\E[W_{2^n}]\le Cn$.

Let $T=2^k$ and $k\ge1$.
By \eqref{eq:Gdet} and $2\sqrt{ab}\le a+b$ for $a,b\ge0$,
\begin{align*}
 A_T+\sqrt{TG_T}
 &\le A_0+U_T+2\sqrt{T G_T}
 \le C(1+U_T+W_T),\\
 \sum_{t=T/2+1}^T m_t^2
 &\le (A_T+\sqrt{TG_T})(W_T-W_{T/2})\\
 &\le C(1+U_T)(W_T-W_{T/2})+C W_T^2.
\end{align*}
For any $B\ge \max\{1,A_0\}$, take $a=B T^{1/r}$. Since $\sqrt{x}\le a+x/a$ for $x\ge0$,
\[
 U_T\le a+\frac{1}{a}\sum_{i=1}^T X_i^2\ind_{\{X_i\le a\}}
              +\sum_{i=1}^T X_i\ind_{\{X_i>a\}}.
\]
For the two sums we bound $W_T-W_{T/2}$ by $W_T$.
Applying \eqref{eq:resample} with $H(T)=\log(\ee T)$ as in Appendix~\ref{app:tails-upper} and using \eqref{eq:tailtrunc} gives
\begin{align*}
 \E[U_T(W_T-W_{T/2})]
 &\le a\E[W_T-W_{T/2}]
  +CT\log(\ee T)\left(\frac{\E[X^2\ind_{\{X\le a\}}]}a+\E[X\ind_{\{X>a\}}]\right)\\
 &\le a\E[W_T-W_{T/2}]+C T^{1/r}B^{1-r} k.
\end{align*}
Here $C$ is independent of $B$ and $k$.

Let $Y_k=(2^k)^\lambda G_{2^k}$. Recalling $\lambda=1-1/r$ and $\E[W_T^2]\le C k^2$, we obtain
\begin{align*}
 \E[Y_k]
 &=2^{-1/r}\E[Y_{k-1}]+T^{-1/r}\E\left[\sum_{t=T/2+1}^T m_t^2\right]\\
 &\le 2^{-1/r}\E[Y_{k-1}]+CB\E[W_{2^k}-W_{2^{k-1}}]
                +C B^{1-r}k+C k^2 2^{-k/r}.
\end{align*}
Summing over $k=1,\ldots,n$ and using $\E[W_{2^n}]\le Cn$ yields
\[
 (1-2^{-1/r})\sum_{k=1}^n\E[Y_k]
 \le 2^{-1/r}\E[Y_0]+CBn+C B^{1-r}n^2+C.
\]
Choosing $B=n^{1/r}$ for sufficiently large $n$, the right hand side is $\cO(n^{1+1/r})=o(n^2)$.
Since $\sum_{k=1}^n k=n(n+1)/2$, we must have $\liminf_{k\to\infty}\E[Y_k]/k=0$.
Choose increasing integers $k_j$ with $\E[Y_{k_j}]/k_j\le2^{-j}$ and take $n_j=2^{k_j}$.
Then
\[
  \sum_{j\ge1}\E\left[\frac{G_{n_j}}{n_j^{1/r-1}\log n_j}\right]
  =\frac1{\log 2}\sum_{j\ge1}\frac{\E[Y_{k_j}]}{k_j}<\infty .
\]
This proves \eqref{eq:tail-small}.

\subsection{The displacement on an interval}
\label{app:tail-motion}

For the lower bound, we take $\eta=1$ and $A_0>0$ as in \eqref{eq:scale}.
We will construct a function $f(x)=\varphi(\ip{e}{x})$ for some unit vector $e$, with $|\varphi'|\le1$.
Let $z_t=\ip{e}{x_t}$.
We first give two estimates valid for \emph{any} such function and direction.
In particular, their constants do not depend on the lengths or the slopes of the different intervals used below.

Since $\|\grad(x_t)\|\le1$, by \eqref{eq:EUtail},
\begin{equation}
  \E[A_{2n}]\le A_0+\sqrt{2n}+\E[U_{2n}]
                 \le C n^{1/r},\qquad
  \E_i^y[A_{2n}]\le C n^{1/r}+\|y\|.
  \label{eq:A2n}
\end{equation}
For the second inequality, we separate the term $\|y\|$ and use \eqref{eq:EUtail} for the other samples.

To study the displacement, let
\begin{equation}
 z_{t+1}-z_t=-\frac{\varphi'(z_t)}
           {\sqrt{A_{t-1}^2+\varphi'(z_t)^2}}+R_t,\qquad
 R_t=\ip{e}{Q_{A_{t-1}}(\mu_t)-Q_{A_{t-1}}(\mu_t+\xi_t)} .
 \label{eq:resid}
\end{equation}
The first term in \eqref{eq:resid} is the step we would take with $\xi_t=0$ and the same previous denominator. For an interval $I$ of consecutive integers, define
\[
   R(I)=\max_{[l,k]\subseteq I}\left|\sum_{t=l}^k R_t\right| .
\]
We claim that, when $i\notin I$,
\begin{equation}
    \E_i^y[R(I)]\le C\left(\sum_{t\in I}\frac1t+
                     \sqrt{\sum_{t\in I}\frac1t}\right).
    \label{eq:window}
\end{equation}
The estimate also holds under the original distribution.

To prove the claim, take $a=A_{t-1}$.
From \eqref{eq:jac}, the derivative of $\nabla Q_a(v)$ in a direction $h$ satisfies
\begin{align*}
 D(\nabla Q_a)(v)[h]
 &=-\frac{\ip{v}{h}I+hv^\top+vh^\top}{(a^2+\|v\|^2)^{3/2}}
   +\frac{3\ip{v}{h}vv^\top}{(a^2+\|v\|^2)^{5/2}},\\
 \|D(\nabla Q_a)(v)[h]\|_{\mathrm{op}}
 &\le\left(\frac{3\|v\|}{(a^2+\|v\|^2)^{3/2}}
           +\frac{3\|v\|^3}{(a^2+\|v\|^2)^{5/2}}\right)\|h\|
 \le \frac{6\|h\|}{a^2}.
\end{align*}
Using the above inequality and \eqref{eq:jac}, we obtain
\begin{align*}
 &\|Q_a(\mu_t+\xi_t)-Q_a(\mu_t)-\nabla Q_a(\mu_t)\xi_t\|\\
 &\quad\le\int_0^1\|\nabla Q_a(\mu_t+v\xi_t)-\nabla Q_a(\mu_t)\|_{\mathrm{op}}\,\|\xi_t\|\,dv\\
 &\quad\le\int_0^1\min\left\{\frac{6v\|\xi_t\|^2}{a^2},\frac{2\|\xi_t\|}{a}\right\}\,dv
 \le\min\left\{\frac{3\|\xi_t\|^2}{a^2},\frac{2\|\xi_t\|}{a}\right\}.
\end{align*}
The linear term has expectation zero. Therefore, for $t\ne i$, \eqref{eq:tailtrunc} and \eqref{eq:Qdiff} give
\begin{align}
 |\E_t[R_t]|&\le\frac{3}{a^2}\E[X^2\ind_{\{X\le a\}}]
                      +\frac{2}{a}\E[X\ind_{\{X>a\}}]\le C a^{-r},\notag\\
 \E_t[R_t^2]&\le4 V(a)\le C a^{-r}.
 \label{eq:residmom}
\end{align}
Writing $I=[l,k]$, define $D_{l-1}=0$ and $D_m=\sum_{t=l}^m(R_t-\E_t[R_t])$ for $l\le m\le k$.
For $[u,v]\subseteq I$, the sum of the centered terms is $D_v-D_{u-1}$.
Since $i\notin I$, $D_m$ is a martingale even if we fix $\xi_i=y$.
By Doob's $L^2$ maximal inequality and orthogonality of the centered terms,
\[
 \E_i^y\left[\max_{l\le m\le k}|D_m|^2\right]\le4\E_i^y[D_k^2]
 =4\sum_{t\in I}\E_i^y[(R_t-\E_t[R_t])^2]
 \le4\sum_{t\in I}\E_i^y[R_t^2].
\]
Combining this inequality with \eqref{eq:rtailnegative} and \eqref{eq:residmom}, we have
\begin{align*}
 R(I)
 &\le\sum_{t\in I}|\E_t[R_t]|+2\max_{l\le m\le k}|D_m|,\\
 \E_i^y[R(I)]
 &\le C\sum_{t\in I}\E_i^y[A_{t-1}^{-r}]
        +4\left(\sum_{t\in I}\E_i^y[R_t^2]\right)^{1/2}\\
 &\le C'\sum_{t\in I}\frac1t+C'\sqrt{\sum_{t\in I}\frac1t}.
\end{align*}
This proves \eqref{eq:window}.

\subsection{Large observations at different scales}
\label{app:many}

The next lemma is useful because the noise distribution is given to us.
It may put most of its mass in different directions at different scales.
We first select a direction using only the distribution. We then analyze the iterations in that direction.

For an integer $T$, consider the set
\[
    \mathcal D_T=\{n=2^k:\sqrt T\le n\le T/4\}.
\]
Each $n\in\mathcal D_T$ corresponds to the iterations $n,\ldots,2n-1$.
These intervals are disjoint and their number is of order $\log T$.
Let $m_n=\lfloor n^{(1+1/r)/2}\rfloor$.
In particular, $m_n=o(n)$ and $m_n/n^{1/r}\to\infty$.

\begin{lemma}\label{lem:blocks}
There exist constants $H>0$, $0<\epsilon<1/100$, $\rho>0$ and $p_0>0$ with the following property.
For every sufficiently large $T$ we can choose $e$ from the $2d$ signed coordinate vectors such that, for any $\varphi$ with $|\varphi'|\le1$, with probability at least $p_0$, at least $\lfloor\rho\log T\rfloor$ of the intervals $[n,2n-1]$ contain an iteration $t$ satisfying
\begin{align}
 &[t-m_n,t+m_n]\subseteq[n,2n-1],\qquad
    A_{2n}\le H n^{1/r},\qquad z_{t+1}-z_t\ge 8\epsilon,\notag\\
 &R([t-m_n,t-1])\le\epsilon,\qquad
   R([t+1,t+m_n])\le\epsilon .
 \label{eq:blockevent}
\end{align}
\end{lemma}

\begin{proof}
Choose $a_1>0$ sufficiently large that $c_2 a_1^{-r}\le 1/4$, and then $a_2>a_1$ such that $c_2 a_2^{-r}\le c_1 a_1^{-r}/2$.
For each signed coordinate vector $e$ let
\[
 \mathcal B_n(e)=\big\{y:a_1 n^{1/r}<\|y\|\le a_2 n^{1/r},\
                       -\ip{e}{y}\ge\|y\|/\sqrt d\big\},
 \qquad q_n(e)=\Prob(\xi\in\mathcal B_n(e)).
\]
Every vector in the specified range of lengths satisfies the direction condition for at least one $e$.
Hence \eqref{eq:tail} implies
\begin{align}
 q_n(e)&\le \frac{1}{4n},&
 \sum_e q_n(e)&\ge\Prob(a_1n^{1/r}<X\le a_2 n^{1/r})
          \ge\frac{c_1 a_1^{-r}-c_2 a_2^{-r}}{n}\ge\frac{c}{n}.
 \label{eq:pigeon}
\end{align}
Summing over $n\in\mathcal D_T$ and choosing the direction with the largest sum gives
\begin{equation}
  \sum_{n\in\mathcal D_T} n q_n(e)\ge c'\log T .
  \label{eq:selecte}
\end{equation}
This choice does not involve $f$ or the realized samples.

Fix such a direction and a possible iteration $t\in[\lceil5n/4\rceil,\lfloor7n/4\rfloor]$.
For large $n$, the two intervals of $m_n$ steps fit inside $[n,2n-1]$.
Set the sample at time $t$ equal to any $y\in\mathcal B_n(e)$.
By \eqref{eq:A2n}, choosing $H$ large enough gives
\[
 \Prob_t^y(A_{2n}> H n^{1/r})\le (C+a_2)/H\le1/8 .
\]
On the complementary event, using $\|\grad(x_t)\|\le1$,
\[
 z_{t+1}-z_t
 =-\frac{\varphi'(z_t)+\ip{e}{y}}{A_t}
 \ge\frac{a_1 n^{1/r}/\sqrt d-1}{H n^{1/r}}\ge 8\epsilon
\]
for a sufficiently small fixed $\epsilon>0$.
For each of the two intervals $I$ in \eqref{eq:blockevent}, $t\notin I$. By \eqref{eq:window},
\[
  \Prob_t^y(R(I)>\epsilon)
 \le\frac{C}{\epsilon}\left(\frac{m_n}{n}+\sqrt{\frac{m_n}{n}}\right)=o(1).
\]
By \eqref{eq:pigeon}, the probability that any other draw in this block lies in $\mathcal B_n(e)$ is at most $1/4$.
It follows by a union bound that with probability at least $1/2$ under $\Prob_t^y$, \eqref{eq:blockevent} holds and there is no other draw in $\mathcal B_n(e)$ in this block.

Integrating over $y\in\mathcal B_n(e)$ gives probability at least $q_n(e)/2$ for this event with the specified time $t$ and $\xi_t\in\mathcal B_n(e)$.
These events are disjoint for different $t$ in the same block.
Thus the probability that \eqref{eq:blockevent} holds for some $t$ in the block is at least $c n q_n(e)$.

Let $N_T$ be the number of blocks satisfying \eqref{eq:blockevent}.
By \eqref{eq:selecte} and linearity of expectation, $\E[N_T]\ge 2\rho\log T$ for some $\rho>0$.
Since $N_T\le|\mathcal D_T|\le C\log T$, we have
\[
 2\rho\log T\le\E[N_T]\le \rho\log T+C\log T\,\Prob(N_T\ge \rho\log T).
\]
This proves the result with $p_0=\rho/C$. The events for different blocks need not be independent.
\end{proof}

\subsection{Construction of a single objective}
\label{app:stair}

For each large $T$, choose a direction as in \eqref{eq:selecte}.
There are only $2d$ choices. Hence there is a fixed direction $e$ for an infinite sequence of integers $T$.
From this sequence choose $T_1,T_2,\ldots$ so that
\begin{equation}
    T_{j+1}\ge T_j^{16},\qquad J_j=\lfloor\rho\log T_j\rfloor,\qquad J_{j+1}\ge4J_j ,
    \label{eq:J}
\end{equation}
where $T_1$ will be sufficiently large.
Each of the short increasing intervals in Figure~\ref{fig:tail} is followed by a decreasing interval of constant slope.
Over each such pair the objective increases by a fixed amount.
After the $J_j$-th pair, we insert a long interval with a small negative derivative.
The extra length will allow a large number of iterates to have the same gradient.

Choose $p=(1+r)/2$ in Lemma~\ref{lem:return}, which is valid since $1<p<r$.
With $D_0$ from that lemma and $\epsilon$ from Lemma~\ref{lem:blocks}, set
\begin{equation}
    D=D_0+6,\qquad h=4\epsilon,\qquad b=\frac{h^2}{8D},
    \qquad g=\frac{h^2}{8}.
    \label{eq:cellconstants}
\end{equation}
Starting with $y_0=0$, define $\varphi(0)=0$ and $\varphi'(z)=-b$ for $z\le0$.
For each $k=1,2,\ldots$, let $q_k=y_{k-1}+D$ and set
\begin{equation}
  \varphi'(y_{k-1}+v)=
   \begin{cases}
    -b+\min\{v,h-v\},&0\le v\le h,\\
    -b,&h\le v\le D .
   \end{cases}
   \label{eq:cell}
\end{equation}
Direct integration gives
\begin{equation}
 \varphi(q_k)-\varphi(y_{k-1})
  =-bD+\int_0^h\min\{v,h-v\}\,dv=-bD+\frac{h^2}{4}=g.
 \label{eq:cellgain}
\end{equation}
If $k$ is not one of the $J_j$, let $y_k=q_k$.

For $k=J_j$, take a small constant $\kappa>0$ to be specified later and define
\begin{equation}
 w_j=\kappa\sqrt{J_j T_j^{-\lambda}},\qquad
 L_j=\frac{gJ_j}{4w_j},\qquad y_k=q_k+2+L_j+D.
 \label{eq:longpart}
\end{equation}
For $T_1$ sufficiently large, $0<w_j<b$.
On $[q_k,y_k]$, we first increase $\varphi'$ linearly from $-b$ to $-w_j$ over length one, keep $\varphi'=-w_j$ for length $L_j$, decrease it linearly back to $-b$ over length one, and keep $\varphi'=-b$ for the remaining length $D$.
Thus the decrease in the function over the added interval is
\begin{equation}
 \varphi(q_k)-\varphi(y_k)
 =b+w_j+w_j L_j+bD
 \le 2b+\frac{gJ_j}{4}+bD\le\frac{gJ_j}{3}
 \label{eq:cellloss}
\end{equation}
for large $T_1$.

We now verify the properties of $f(x)=\varphi(\ip{e}{x})$.
The derivative of $\varphi$ is continuous, bounded in absolute value by one and $1$-Lipschitz.
Using \eqref{eq:J}, \eqref{eq:cellgain} and \eqref{eq:cellloss},
\[
 \varphi(y_k)\ge kg-\frac{g}{3}\sum_{j:J_j\le k}J_j
 \ge kg-\frac{4gk}{9}\ge\frac{kg}{2}.
\]
The minimum over $[y_{k-1},q_k]$ is attained at $y_{k-1}+b$ with value $\varphi(y_{k-1})-b^2/2$.
On each added interval the function decreases to $\varphi(y_k)>0$.
It follows that $f$ is bounded below and $x_1=be$ is a global minimizer.
In particular, we can take any $\Delta_f\ge0$.

\subsection{Reaching the long interval}
\label{app:reach}

Fix $j$ and put $T=T_j$, $J=J_j$.
By Lemma~\ref{lem:return} and \eqref{eq:Aevent}, we can take a deterministic $N$ so large that the denominator bound and \eqref{eq:return} hold for all the indicated intervals starting after or at $N$, except on an event of probability at most $p_0/4$.
Take $N$ also large enough that $t^{-(1-1/p)/2}\le b\le t^{1/4}$ for $t\ge N$.
We work on the event where these bounds hold.

For every $k$, $\varphi'=-b$ throughout the last $D_0+2$ units to the left of $y_k$ and of $q_k$, by \eqref{eq:cellconstants} and \eqref{eq:cell}.
Once the iterate reaches or exceeds either point after time $N$, it cannot subsequently move more than $D_0+1$ to its left by \eqref{eq:protected}.
Also $z_N\ge -N$ since every step has length at most one.
Applying \eqref{eq:protected} at $-N$ gives $z_t\ge -N-D_0-1$ for all $t\ge N$.

We claim that each block satisfying \eqref{eq:blockevent} allows us to reach the next point in the list
\begin{equation}
        y_1,\ y_2,\ \ldots,\ y_{J-1},\ q_J .
        \label{eq:targetlist}
\end{equation}
Here reaching a point means that $z_t$ is at least that point at some iteration.
Let $k$ be the index of the next point, and write $y=y_{k-1}$.
For $k>1$, the preceding point $y$ has been reached after time $N$.
For $k=1$ we use the lower bound $-N-D_0-1$ just obtained.
Consider a block $[n,2n-1]$ satisfying \eqref{eq:blockevent}, with the preceding point reached by time $n$ when $k>1$.
We prove the claim in three steps.

\paragraph{Before the large observation.}
Let $t$ be the time in \eqref{eq:blockevent} and $m=m_n$.
Throughout this block, the denominator in the first term of \eqref{eq:resid} is at most $H n^{1/r}+1$.
For all sufficiently large $j$,
\begin{equation}
  \frac{m}{H n^{1/r}+1}\ge c n^{\lambda/2}\ge c T_j^{\lambda/4}.
  \label{eq:many-steps}
\end{equation}
If $z_i<y$ for $i=t-m,\ldots,t$, then $\varphi'(z_i)=-b$ for these $i$.
Indeed, the iterate is within $D_0+1$ of $y$ on its left for $k>1$, and the entire negative half line has derivative $-b$ for $k=1$.
Thus, by \eqref{eq:resid} and \eqref{eq:blockevent},
\[
 z_t\ge y-N-D_0-1+\frac{bm}{H n^{1/r}+1}-\epsilon> y ,
\]
a contradiction.
If $z_t<y$, take the last $i\in[t-m,t-1]$ with $z_i\ge y$.
The first term in \eqref{eq:resid} at $i$ is at least $-1/(c_0\sqrt n)$, and the subsequent deterministic terms up to $t-1$ are nonnegative.
Therefore, in all cases,
\begin{equation}
   z_t\ge y-\frac{1}{c_0\sqrt n}-\epsilon\ge y-2\epsilon.
   \label{eq:prewindow}
\end{equation}

\paragraph{At the large observation.}
By \eqref{eq:blockevent} and \eqref{eq:prewindow},
\begin{equation}
 z_{t+1}\ge y+6\epsilon=y+h+2\epsilon.
 \label{eq:pastpeak}
\end{equation}
This places the iterate to the right of the entire interval on which $\varphi'$ can be positive in \eqref{eq:cell}.

\paragraph{After the large observation.}
If the next point in \eqref{eq:targetlist} has already been reached, the claim follows.
Otherwise, up to this next point and to the right of $y+h$, the derivative is negative.
For an ordinary interval of length $D$, its magnitude is $b$.
When $k=J_i$ for some $i<j$, the interval also contains the added part from \eqref{eq:longpart}, and the magnitude is at least $w_i$.
For $k=J$ we only need to reach $q_J$, so the magnitude up to that point is $b$.

We first show that the iterate cannot return to $y+h$ in the next $m$ updates unless it has already reached the next point.
Indeed, up to a first such return, the deterministic terms in \eqref{eq:resid} are positive, while the total error of any prefix is at most $\epsilon$ in magnitude.
If the derivative has magnitude at least $w$ on the part to be traversed, the displacement over these updates, unless the next point is reached earlier, is at least
\[
     \frac{w m}{H n^{1/r}+1}-\epsilon.
\]
This exceeds $D$ for $w=b$ and large $j$ by \eqref{eq:many-steps}.
For an earlier added part indexed by $i<j$, the ratio of the entire length to the minimum slope magnitude is
\begin{align}
 \frac{2D+2+L_i}{w_i}
 &=\frac{2D+2}{\kappa}\sqrt{\frac{T_i^\lambda}{J_i}}
     +\frac{g}{4\kappa^2}T_i^\lambda
 \le C T_{j-1}^\lambda=o(T_j^{\lambda/4}).
 \label{eq:oldlength}
\end{align}
The last step follows from \eqref{eq:J}.
Again \eqref{eq:many-steps} shows that the next point must be reached.
Thus we have reached the next point by time $t+m+1\le2n$.
We can apply the same argument to the next block even if it starts at time $2n$.

By Lemma~\ref{lem:blocks}, there are at least $J$ such blocks with probability at least $p_0$.
For large $j$, all blocks start after $N$ and end before $T/2$.
Consequently, with probability at least $3p_0/4$, $q_J$ has been reached by time $T/2$, and the iterate stays above $q_J-D_0-1$ afterwards.

\subsection{The rate and the almost sure lower bound}
\label{app:powersfinish}

On $[q_J-D_0-1,q_J+1+L_j]$, we have $|\varphi'|\ge w_j$.
It remains to control the probability of leaving through the right endpoint before time $T$.
If this occurs, consider the last crossing of $q_J+1$ from the left before the first exit.
The step that crosses this point has length at most one.
All steps starting after the crossing and before the exit have $\varphi'(z_t)=-w_j$.
Summing \eqref{eq:resid} over these steps gives
\[
   L_j-1\le w_j\sum_{t=1}^T\frac{1}{A_{t-1}}+R([1,T]).
\]
By Markov's inequality, \eqref{eq:rtailnegative}, \eqref{eq:window} and \eqref{eq:longpart},
\begin{align}
 \Prob\left(\max_{t\le T}z_t>q_J+1+L_j\right)
 &\le \frac{Cw_j\sum_{t=1}^Tt^{-1/r}+C\log(\ee T)}{L_j-1}\notag\\
 &\le C'\frac{w_j^2T^\lambda+w_j\log(\ee T)}{gJ_j}
 =\frac{C'\kappa^2}{g}+o(1).
 \label{eq:tail-exit}
\end{align}
The constants on the right are independent of $\kappa$, since the bounds in \eqref{eq:rtailnegative} and \eqref{eq:window} are uniform for $|\varphi'|\le1$.
Choose $\kappa$ small enough that \eqref{eq:tail-exit} is at most $p_0/4$ for all sufficiently large $j$.
This choice is consistent with \eqref{eq:oldlength}, since that estimate holds for each fixed $\kappa>0$.

Combining the last two probability estimates, we obtain for some $c>0$,
\begin{equation}
 \Prob\left(G_{T_j}\ge c T_j^{-\lambda}\log T_j\right)\ge p_0/2 .
 \label{eq:lower-block}
\end{equation}
Indeed, at least half of the iterates have gradient norm at least $w_j$ on the intersection of the two events, and $w_j^2=\kappa^2 J_jT_j^{-\lambda}$.
This proves \eqref{eq:tail-fixed}.
For the lower bound in \eqref{eq:tail-bound} at any given large $T$, simply take the direction in \eqref{eq:selecte} for this $T$ and insert only one long interval at $J=\lfloor\rho\log T\rfloor$.
All constants are uniform in this choice, and there is no earlier long interval to cross.
This proves \eqref{eq:tail-bound}.

Finally, we show that the event in \eqref{eq:lower-block} occurs infinitely often almost surely for the single objective in Appendix~\ref{app:stair}.
The lower bound by a positive probability alone would not suffice for this conclusion.
We show that it still holds, for large $j$, after fixing any finite number of initial samples.

Fix the first $l$ samples, so $A_l$ and $x_{l+1}$ are now fixed.
For $t\ge 2l+4$, at least $t-l-2\ge t/2$ of the first $t-1$ samples are still random, even if one more sample is set to an arbitrary value.
For $v\ge A_0$, repeating the product estimate in \eqref{eq:laplace} over just these samples gives
\[
 \E_i^y[\exp(-A_{t-1}^2/v^2)\mid \xi_1,\ldots,\xi_l]
 \le\exp(-c(t-l-2)V_0(v))\le\exp(-ctV_0(v)/2)
 \qquad(i>l).
\]
The same arguments as in Appendices~\ref{app:inverse} and~\ref{app:return} give \eqref{eq:rtailnegative} and the estimate for \eqref{eq:Aevent} with constants independent of the fixed samples.
In \eqref{eq:A2n}, the upper bound becomes $A_l+C n^{1/r}+\|y\|$, and $A_l\le n^{1/r}$ once $n$ is large.
Thus we can use the same $H$ in Lemma~\ref{lem:blocks}, chosen at the outset with $C+1$ in place of $C$.
The two intervals in \eqref{eq:blockevent} start after $2l+4$ for large $j$, so their bounds in \eqref{eq:window} are unchanged.
The direction chosen in \eqref{eq:selecte} depends only on the noise distribution and is the same as before.

We may increase $N$ to be at least $2l+4$ in Appendix~\ref{app:reach}.
The inequality $z_N\ge -N$ still holds, and the lower bound in \eqref{eq:many-steps} eventually exceeds any fixed constant.
In \eqref{eq:tail-exit}, the first $2l+4$ terms contribute at most $(2l+4)(w_j/A_0+2)$ to the numerator, which is $o(L_j)$.
It follows that for the events $E_j=\{G_{T_j}\ge c T_j^{-\lambda}\log T_j\}$ with the same $c$ as in \eqref{eq:lower-block},
\begin{equation}
 \liminf_{j\to\infty}\Prob(E_j\mid \xi_1,\ldots,\xi_l)\ge p_0/2 .
 \label{eq:conditional-block}
\end{equation}
Let $E=\bigcap_{k\ge1}\bigcup_{j\ge k}E_j$.
For every $l$, \eqref{eq:conditional-block} implies
\[
 \Prob(E\mid \xi_1,\ldots,\xi_l)
   =\lim_{k\to\infty}\Prob\left(\bigcup_{j\ge k}E_j\,\middle|\,\xi_1,\ldots,\xi_l\right)
   \ge p_0/2 .
\]
Since $E$ is determined by the full sequence of samples, the martingale convergence theorem gives
$\Prob(E\mid \xi_1,\ldots,\xi_l)\to\ind_E$ almost surely as $l\to\infty$.
Thus $\ind_E\ge p_0/2$ almost surely, proving \eqref{eq:tail-as}.
This completes the proof of Theorem~\ref{thm:tail}.

\section{Proof of Theorem~\ref{thm:coord}}
\label{app:coord}

The denominator in \eqref{eq:coord} depends on the magnitude of one coordinate of the noise.
In general, a bound on $\E[\|M(X)\|^s]$ does not give the same bound on the conditional mean of that coordinate given its own magnitude.
We first show how to control the bias using the two moments in Assumption~\ref{ass:moment}.
Throughout this section, constants can depend on $d$.

\subsection{Upper bound}

Let $\xi^{(k)}$ denote the $k$-th coordinate of $\xi$.
For any $a\ge A_0$, define
\[
  V_k(a)=\E\left[\min\left\{1,\frac{|\xi^{(k)}|^2}{a^2}\right\}\right],
  \qquad u_k(a)=\left|\E\left[\frac{a\xi^{(k)}}{\sqrt{a^2+|\xi^{(k)}|^2}}\right]\right|.
\]
If $\xi^{(k)}=0$ almost surely, then $u_k(a)=0$. Otherwise $V_k(a)>0$.
Using $\E[\xi^{(k)}]=0$ and splitting the expectation according to the full norm $X$, we obtain for any $R>0$,
\begin{align}
 u_k(a)
 &\le \E\left[|\xi^{(k)}|\left(1-\frac{a}{\sqrt{a^2+|\xi^{(k)}|^2}}\right)
                   \ind_{\{X\le R\}}\right]\notag\\
 &\quad +\left|\E\left[\frac{a\xi^{(k)}}{\sqrt{a^2+|\xi^{(k)}|^2}}
                     \ind_{\{X>R\}}\right]\right|
       +\left|\E[\xi^{(k)}\ind_{\{X>R\}}]\right|\notag\\
 &\le R V_k(a)+a\Prob(X>R)+\E[\|M(X)\|\ind_{\{X>R\}}]\notag\\
 &\le R V_k(a)+a\frac{\E[X^p]}{R^p}
       +\big(\E[\|M(X)\|^s]\big)^{1/s}
          \left(\frac{\E[X^p]}{R^p}\right)^{1-1/s}\notag\\
 &\le R V_k(a)+C aR^{-p}+C R^{1-s'} .
 \label{eq:coord-split}
\end{align}
Here the event $\{X>R\}$ depends only on $X$, so we can condition on $X$ in the last term on the second line.
The next step follows from Markov's inequality and H\"older's inequality.

We choose
\[
   R=\max\left\{V_k(a)^{-1/s'},\left(\frac{a}{V_k(a)}\right)^{1/(p+1)}\right\}.
\]
For this choice,
\begin{align*}
 R^{1-s'}&\le V_k(a)^{1-1/s'},\qquad
 aR^{-p}\le a^{1/(p+1)} V_k(a)^{p/(p+1)},\\
 R V_k(a)&\le V_k(a)^{1-1/s'}+a^{1/(p+1)} V_k(a)^{p/(p+1)} .
\end{align*}
Substituting into \eqref{eq:coord-split}, squaring and dividing by $a$, we have
\begin{equation}
 \frac{u_k(a)^2}{a}
 \le C\left(\frac{V_k(a)^{2-2/s'}}{a}
      +\frac{V_k(a)^{2p/(p+1)}}{a^{(p-1)/(p+1)}}\right).
 \label{eq:coord-bias}
\end{equation}

Set $a=A_{t-1,k}$. Lemma~\ref{lem:A} applies to each coordinate with nonzero noise since $\nabla_k f(x_t)$ is determined before drawing $\xi_t$.
In particular, $\E_i^z$ here fixes the entire vector $\xi_i=z$.
By the calculation in \eqref{eq:Bt} with $s'$ in place of $s$,
\begin{align}
 \left(\E_i^z\left[\left(\frac{u_k(a)^2}{a}\right)^2\right]\right)^{1/2}
 &\le C t^{2/s'-5/2}
     +\frac{C}{A_0^{(p-1)/(p+1)}}\left(\E_i^z[V_k(a)^{4p/(p+1)}]\right)^{1/2}\notag\\
 &\le C t^{2/s'-5/2}+C t^{-2p/(p+1)} .
 \label{eq:coord-H}
\end{align}
The second term is summable since $p>1$. Also $s'-p=1-p/s\ge0$ and $s-s'=(s-p)(1-1/s)\ge0$.
Thus, summing over $t$ and $k$ gives \eqref{eq:Hreq} with $H(T)=C H_{s'}(T)$ and $B_t=\sum_{k=1}^d u_k(A_{t-1,k})^2/A_{t-1,k}$.

We give the remaining changes to the proof of Theorem~\ref{thm:upper}.
Write $\mu_{t,k}=\nabla_k f(x_t)$ and use
\[
 w_t=\sum_{k=1}^d \frac{\mu_{t,k}^2}{A_{t-1,k}+|\mu_{t,k}|},\qquad
 W_T=\sum_{t=1}^T w_t,\qquad Z_t=\sum_{k=1}^d\frac{g_{t,k}^2}{A_{t,k}^2}.
\]
For $t\ne i$, define
\[
 N_{t,k}=\frac{\mu_{t,k} g_{t,k}}{A_{t,k}}
        -\E_t\left[\frac{\mu_{t,k} g_{t,k}}{A_{t,k}}\right],
 \qquad N_t=\sum_{k=1}^d N_{t,k}.
\]
Applying Lemma~\ref{lem:drift} to each coordinate and using smoothness give
\[
 c\eta w_t\le f(x_t)-f(x_{t+1})+C\eta B_t+\frac{L\eta^2}{2}Z_t-\eta N_t.
\]
At $t=i$, we use
\[
 w_i\le\sum_{k=1}^d |\mu_{i,k}|\le\sqrt d\,m_i,\qquad
 \left|\sum_{k=1}^d\frac{\mu_{i,k}g_{i,k}}{A_{i,k}}\right|\le\sqrt d\,m_i .
\]
Moreover, since $\|x_{t+1}-x_t\|\le\eta\sqrt d$, we have
\begin{align*}
 m_t&\le\sqrt{2L\Delta_f}+L\eta\sqrt d\,(t-1),\\
 \sum_{t=1}^T Z_t
 &\le d+\sum_{k=1}^d\log\left(1+A_0^{-2}
                      \sum_{t\le T,\,t\ne i} g_{t,k}^2\right)
 \le d+d\log\left(1+A_0^{-2}\sum_{t\le T,\,t\ne i}\|g_t\|^2\right).
\end{align*}
Consequently, \eqref{eq:Z2} and \eqref{eq:mi} still hold.
For the centered terms, the scalar bound in Appendix~\ref{app:weight} gives
\[
 \E_t[N_t^2]\le d\sum_{k=1}^d\E_t[N_{t,k}^2]
 \le C d\sum_{k=1}^d\frac{\mu_{t,k}^2}{A_{t-1,k}+|\mu_{t,k}|}=Cd w_t .
\]
This step does not require independence between coordinates.
Substituting these bounds into the argument from \eqref{eq:energy} to \eqref{eq:Wfinal} gives $\E_i^z[W_T^2]\le C H_{s'}(T)^2$.
Finally,
\begin{align*}
 A_{t-1,k}+|\mu_{t,k}|
 &\le A_0+\left(\sum_{i=1}^T\|g_i\|^2\right)^{1/2}+\sqrt{T G_T}
 \le A_0+U_T+2\sqrt{T G_T},\\
 TG_T&\le (A_0+U_T+2\sqrt{T G_T}) W_T
 \le (A_0+U_T) W_T+\frac{TG_T}{2}+2W_T^2.
\end{align*}
This gives \eqref{eq:Gdet}. Applying Appendices~\ref{app:unweight} and~\ref{app:upperconclusion} with $s'$ in place of $s$ gives all the upper bounds, including \eqref{eq:converges} under \eqref{eq:coordcond}.

\subsection{Lower bound}

If $s'\ge4/3$, the power in \eqref{eq:gamma} with $s'$ in place of $s$ is $1/p-1$.
To attain it, take the function and the symmetric noise in Appendix~\ref{app:convex} in the first coordinate and set the other noise coordinates to zero.
Then $M(X)=0$, so Assumption~\ref{ass:moment} holds for the original $s$.
The first coordinate follows exactly the same recursion as in Appendix~\ref{app:convex}.

It remains to consider $s'<4/3$. This includes every case with $1/p+2/s'\ge5/2$ since $p>1$.
We use the scalar construction in Appendix~\ref{app:example} with $s'$ in place of $s$.
As before, for \eqref{eq:slow} and \eqref{eq:osc-exp}--\eqref{eq:osc-path} we use the choice with bounded derivative.
Let $\varphi$ denote that scalar function. Take $f(x)=\varphi(x^{(1)})$ on $\R^2$, where $x^{(1)}$ is the first coordinate. Set $x_1=0$ and $\eta=1$.
In \eqref{eq:coord}, the first coordinate is unaffected by the second one. We use the second coordinate to satisfy the moment condition of order $s$.

Recall $T_j,S_j,c_j,H_j$ in \eqref{eq:scales}. For $j\ge j_0$, let
\[
 \pi_j=\frac1{j^4 S_j},\qquad P_j=c_j\pi_j^{-1/s'},\qquad
 q=1-\sum_{j\ge j_0}\left(\frac{1}{T_j}+\pi_j+\pi_j^{p/s'}\right),
 \qquad m=\sum_{j\ge j_0}\pi_j P_j .
\]
At each iteration we draw an independent sample according to
\begin{equation}
 \begin{array}{c|ccccc}
 \text{Value of }\xi &(1/2,0)&(-1/2,0)&(\pm H_j,0)&(P_j,0)&(0,\pm P_j)\\ \hline
 \text{Probability}& q/2-m&q/2+m&1/(2T_j)&\pi_j&\pi_j^{p/s'}/2
 \end{array}
 \label{eq:coord-noise}
\end{equation}
where the last three columns are included for every $j\ge j_0$. In the columns with two signs, the stated probability is for each sign.
Since $\pi_j$ decreases at least geometrically and $p/s'>0$, we can ensure $q/2\pm m\ge1/4$.
Both coordinates have mean zero. Also,
\begin{align*}
 \E[X^p]
 &=2^{-p}q+\sum_{j\ge j_0}
       \left(\frac{H_j^p}{T_j}+(\pi_j+\pi_j^{p/s'})P_j^p\right)\\
 &=2^{-p}q+\sum_{j\ge j_0} c_j^p(2+\pi_j^{1-p/s'})
 \le2^{-p}+3\sum_{j\ge j_0}c_j^p\le1
\end{align*}
for large $j_0$.

Group the three outcomes $(P_j,0),(0,P_j),(0,-P_j)$ together.
The first coordinate has mean $\pi_jP_j/(\pi_j+\pi_j^{p/s'})$ within this group and the second has mean zero.
The contribution of this group to the moment of order $s$ is
\begin{align*}
 (\pi_j+\pi_j^{p/s'})
       \left(\frac{\pi_jP_j}{\pi_j+\pi_j^{p/s'}}\right)^s
 &\le \pi_j^s P_j^s(\pi_j^{p/s'})^{1-s}\\
 &=c_j^s\pi_j^{s-[s+p(s-1)]/s'}=c_j^s,
\end{align*}
where the last equality uses $ss'=s+p(s-1)$.
The two outcomes $(\pm H_j,0)$ form a group of mean zero.
If some groups have the same norm, conditioning only on $X$ averages their means, which can only decrease the moment by Jensen's inequality.
Hence
\[
    \E[\|M(X)\|^s]\le 2^{-s}q+\sum_{j\ge j_0}c_j^s\le1 .
\]

It remains to check the trajectory.
Compared with \eqref{eq:noise} for $s'$, the first coordinate in \eqref{eq:coord-noise} simply moves equal amounts of probability from $1/2$ and $-1/2$ to zero.
For each $j$, count every zero in the first coordinate as an ordinary draw, regardless of the value in the second coordinate.
Then the excluded outcomes in the first coordinate are exactly the same as in \eqref{eq:u}.
In particular,
\[
  -\E[\xi^{(1)}\mid\text{ordinary}]
     =\frac{\sum_{i\ge j}\pi_i P_i}{1-\sum_{i\ge j}(1/T_i+\pi_i)}
     =2u_j .
\]
The ordinary draws still belong to $[-R_j,R_j]$, and the probabilities of $1/2$ and $-1/2$ are at least $1/4$.
Thus the bounds in Lemma~\ref{lem:ordinary}, \eqref{eq:Aevent} and Appendix~\ref{app:events} still hold.
In particular, the signs of the first occurrences of the pairs $(\pm H_l,0)$ are independent uniform random signs, as required in \eqref{eq:many-signs}.
For the small subsequence in \eqref{eq:small-subseq}, the scalar moment estimate also follows exactly as in \eqref{eq:s-noise},
\[
 \E\left[\left|\E[\xi^{(1)}\mid |\xi^{(1)}|]\right|^{s'}\right]
   \le 2^{-s'}q+\sum_{j\ge j_0}\pi_j P_j^{s'}
   =2^{-s'}q+\sum_{j\ge j_0}c_j^{s'}\le1 .
\]
Since $\|\grad(x_t)\|^2=|\varphi'(x_{t,1})|^2$, Appendices~\ref{app:oldparts}--\ref{app:consequences} give \eqref{eq:slow} at equality and \eqref{eq:osc-exp}--\eqref{eq:osc-path} when $1/p+2/s'>5/2$.
The original choice of $b_j$ in \eqref{eq:parts} gives the power $1/p+2/s'-5/2$. With bounded gradients, taking $\min\{b_j,1/4\}$ gives $\min\{1/p+2/s'-5/2,0\}$.
Adding zero coordinates and applying \eqref{eq:scale} proves the result for any fixed $d\ge2$ and $\eta,A_0>0$.

\end{document}